\documentclass[11pt]{article}

\usepackage[T1]{fontenc}
\usepackage{fullpage}
\usepackage{paralist}
\usepackage{subcaption}
\usepackage{authblk}
\usepackage{xpatch}
\usepackage{dsfont}

\newcommand{\quotes}[1]{``#1''}
\usepackage{subcaption}
\usepackage{enumerate,enumitem}
\usepackage{tikz}
\usepackage{dsfont}
\usepackage{lmodern,amsmath,amsthm,amsfonts,amssymb,graphicx,float,microtype,thmtools,underscore,mathtools,anyfontsize} 
\usepackage[dvipsnames,svgnames,table]{xcolor}
\usepackage[unicode=true]{hyperref}
\hypersetup{ 
	colorlinks,
	linkcolor={black},
	citecolor={black},
	urlcolor={blue!60!black},
	pdftitle={Notes},
	pdfauthor={Florian Brentle, Alice Lacaze-Masmonteil, and Torsten Ueckerdt} }

\usepackage{breakurl}
\usepackage[backend=biber,sorting=nyt,maxbibnames=9,natbib=true]{biblatex}
\DeclareFieldFormat[article]{title}{#1}
\DeclareFieldFormat[article]{journaltitle}{\textit{#1}}
\DeclareFieldFormat[article]{number}{(#1)}
\DeclareFieldFormat{pages}{#1}
\DeclareFieldFormat{year}{#1}

\newcommand{\ccs}{cc_{\textrm{spread}}}
\newcommand{\elim}{\textrm{elim}_{k}}
\xpatchbibmacro{volume+number+eid}{%
  \setunit*{\adddot}%
 }{%
}{}{}

\renewbibmacro{in:}{}
\renewbibmacro*{date}{\printfield{year}}

\graphicspath{{./figures/}}

\usepackage[noabbrev,capitalise]{cleveref}
\crefname{lem}{Lemma}{Lemmas}
\crefname{thm}{Theorem}{Theorems}
\crefname{def}{Definition}{Definitions}
\crefname{cor}{Corollary}{Corollaries}
\crefname{construction}{Construction}{Constructions}
\crefname{prop}{Proposition}{Propositions}
\crefname{conjecture}{Conjecture}{Conjectures}
\crefname{openproblem}{Open Problem}{Open Problems}
\crefformat{equation}{(#2#1#3)}
\Crefformat{equation}{Equation #2(#1)#3}

\renewcommand{\thefootnote}{\fnsymbol{footnote}}
\allowdisplaybreaks
\theoremstyle{plain}
\newtheorem{theorem}{Theorem}[section]
\newtheorem{lemma}[theorem]{Lemma}

\newtheorem{proposition}[theorem]{Proposition}
\newtheorem{observation}[theorem]{Observation}
\newtheorem{conjecture}[theorem]{Conjecture}
\newtheorem{definition}[theorem]{Definition}
\newtheorem{construction}[theorem]{Construction}
\newtheorem{question}[theorem]{Question}
\theoremstyle{definition}

\def\epsilon{\varepsilon}
\DeclareMathOperator{\dist}{dist}
\DeclareMathOperator{\girth}{girth}

\begin{document}
	
\author[1]{Florian Brendle}

\author[2]{Alice Lacaze-Masmonteil\,\thanks{Supported by the Pacific Institute for the Mathematical Sciences (PIMS) and Centre National de la Recherche Scientifique (CNRS) Fellowship}}

\author[3]{Torsten Ueckerdt\,\thanks{Funded by the Deutsche Forschungsgemeinschaft (DFG, German Research Foundation) -- 532213793}}

\affil[1,3]{\small{Institute of Theoretical Informatics, Karlsruhe Institute of Technology, Karlsruhe, Germany}}

\affil[2]{\small{Department of Mathematics, University of Auckland, Auckland, New Zealand}}

\title{The game of Cops and Attacking Robbers: when the cops need backup}
\date{}
\maketitle

\begin{abstract}
This paper considers the game of Cops and Attacking Robbers played on graphs. Introduced by Bonato et al.\ (2013), this game is played with the rules of the original game of Cops and Robbers with the exception that the robber is now given the ability to attack an adjacent cop, thereby removing this cop from play. The minimum number of cops required to guarantee the robber's capture on a graph $G$ under this new set of rules is known as the $cc$-number of $G$, denoted $cc(G)$. In this paper, we answer a question of Bonato et al.\ (2013) in the affirmative by establishing the existence of connected graphs with $c(G)=k$ and $cc(G)=2k$, where $c(G)$ is the cop number of $G$, for all $k\in \mathbb{N}$, which also confirms two conjectures of Clow et al.\ (2025). Furthermore, we disprove a conjecture of Clow et al.\ on the minimality of the order of connected graphs with $c(G)=k$ and $cc(G)=2k$ when $k \in \{2,3\}$. We also derive tight upper bounds on the $cc$-number of the Cartesian product and strong product of graphs which allows us to show that for most Hamming graphs,  $cc(G)=\frac{3}{2}c(G)$. Lastly, we show that the problem of determining whether $k$ cops have a winning strategy on $G$ is EXPTIME-complete. 
\end{abstract}


    
\renewcommand{\thefootnote}{\arabic{footnote}}

\section{Introduction}

\maketitle

Originally introduced in \cite{nowakowski, quilliot}, the game of Cops and Robbers played on graphs is a turn-based pursuit-evasion game played between two opponents. One opponent consists of a set of $k\geq 1$ cops which play against a single robber. The game is played on a graph $G$ with the cops and robber alike sitting on the vertices of $G$. The cops first select their starting positions followed by the robber. Both sets of players play with perfect information, meaning that each set of players is aware of its opponent's position(s) on the graph. 
At the beginning of their turn, each cop can move to an adjacent vertex, or remain at their current vertex; likewise for the robber. The cops and the robber will then alternate turns. The cops win if, after a finite number of turns, one of the cops occupies the same vertex as the robber, thereby capturing them. 
The robber wins if they can indefinitely evade capture.

Given $k \in \mathbb{N}$, a graph is \emph{$k$-copwin} if $k$ cops can guarantee the robber's capture within a finite number of turns. A $1$-copwin graph is simply referred to as a \emph{copwin graph}. 
The \emph{cop-number of $G$} is defined as $c(G)=\min\{ k \in \mathbb{N} \mid G \ \textrm{is $k$-copwin}\}$. The game of Cops and Robbers played on graphs has garnered considerable attention. A characterization of copwin graphs was obtained by Nowakowski and Winkler \cite{nowakowski} and Quilliot \cite{quilliot}. Clarke and MacGillivray \cite{Mac} then gave a characterization of $k$-copwin graphs for $k \geq 2$. For more details on the rich history of this game, see the monograph \cite{book} by Bonato and Nowakowski.

In addition, numerous variations of the game of Cops and Robbers have been introduced. In many of these, a mechanic is added that makes it more difficult for the cops to capture the robber.
For example, one can restrict the cops' visibility~\cite{hyper}, require the cops to fully surround the robber~\cite{BURGESS2020552,clarke2026eternally,jungeblut2025cops}, allow the robber to cross $t>1$ edges on their turn~\cite{Fast}, or give the robber the power to eliminate a cop~\cite{bonato, ambush, clow, das}. This paper will focus on this very last mechanic by considering a variant of the game that is called \emph{Cops and Attacking Robbers}.

\paragraph{Cops and Attacking Robbers}
Introduced in \cite{bonato}, the game of Cops and Attacking Robbers follows the same rule as the game of Cops and Robbers with the exception that the robber can \emph{attack} a cop.
Specifically, if the robber is adjacent to a cop at the beginning of the robber's turn, he can move onto that cop's vertex and remove this cop from play. The robber may attack at most one cop per turn. 
As before, the cops win if after the cops' turn at least one cop occupies the same vertex as the robber.
In particular, a cop captures the robber (and is not eliminated) if the cop moves onto the robber's vertex.
Under this additional rule, the \emph{$cc$-number of a graph $G$}, denoted $cc(G)$, is the minimum number of cops required to guarantee the robber's capture within a finite number of turns.
We remark that the robber cannot attack a cop on his initial turn by selecting a vertex occupied by a cop.
Furthermore, note that the cops do not necessarily lose if one of them is attacked. Bonato et al.\ \cite{bonato} initially investigate the $cc$-number of various graph classes including bipartite graphs and diameter~2 graphs in which $K_{1,m}$ does not appear as an induced subgraph.

In \cite{bonato}, Bonato et al.\ ask how large the $cc$-number of a graph can be relative to its cop-number. They make the observation that $2c(G)$ cops have a winning strategy in the game of Cops and Attacking Robbers by having $c(G)$ pairs of cops execute a winning strategy from the regular game of Cops and Robbers. One cop in each pair plays a winning strategy from the original game while the second cop provides back-up by remaining at distance one from the first cop. Therefore, if a cop is ever attacked, the robber is captured on the cops' next turn by the surviving cop in the pair. This gives rise to the following observation. Here $\gamma(G)$ denotes the domination number of $G$; see \cref{S:ter} for a definition.

\begin{observation}[Bonato et al.\ \cite{bonato}]
    \label{obs:obvious}
    For all graphs $G$:
    \[
        c(G) \leq cc(G) \leq \min\{\gamma(G), 2c(G)\}
    \]
\end{observation}

It is not too difficult to see that $cc(G)=1$ if and only if $G$ has a universal vertex, as shown in~\cite{bonato}. A preliminary investigation on well-known classes of graphs such as trees, cycles, copwin graphs, and graphs of small order suggests that $cc(G) \leq c(G)+1$ \cite{bonato}. However, Bonato et al.\ provide a graph with cop-number two and $cc$-number four. Motivated by this example, Bonato et al.\ asked if it was possible to construct for every $k \in \mathbb{N}$ a graph for which $c(G)=k$ and $cc(G)=2k$. This very question was one of the key motivators of Clow et al.'s paper \cite{clow} which aimed to find other graphs with gap between $c(G)$ and $cc(G)$ greater than two. They succeeded in doing so by constructing 17 graphs with $cc(G)=6$ and $c(G)=3$. As a result, Clow et al.\ made the following two conjectures. 

\begin{conjecture}[Clow et al.\ \cite{clow}]
    \label{con:deltak}
    For each $k \in \mathbb{N}$, there exists a connected graph $G$ such that $cc(G)-c(G)\geq k$.  
\end{conjecture}

\begin{conjecture}[Clow et al.\ \cite{clow}]
    \label{con:2k}
    For each $k \in \mathbb{N}$, there exists a connected graph $G$ such that $c(G)=k$ and $cc(G)=2k$. 
\end{conjecture}

Observe that, in \cref{con:deltak,con:2k}, we require $G$ to be connected.
Otherwise, one can trivially construct a graph with $c(G)=k$ and $cc(G)=2k$ by letting $G$ be the vertex-disjoint union of $k$ copwin graphs with no universal vertex. Lastly, note that \cref{con:2k} implies \cref{con:deltak}.

As stated above, \cref{con:deltak,con:2k} have been confirmed for $k=3$ by Clow et al.~\cite{clow}. Their argument relies on constructing graphs whose $cc$-number could be bounded from below by twice their minimum degree.
Then, using computer assistance, they found that the cop-number of these graphs was exactly the minimum degree (three).
\cref{obs:obvious} then implies that their $cc$-number must be six.
This approach is limited due to the fact that computer assistance is required to compute the cop-number.

In this paper we shall prove both, \cref{con:deltak,con:2k}. In fact, we provide two distinct constructions that resolve \cref{con:deltak}. Inspired from the work of Bonato and Burgess \cite{MR3085764}, the first construction, which also resolves \cref{con:2k}, uses the incidence graph of a particular design and a proper edge colouring of this graph to obtain the desired example. To compute the exact $cc$-number of this graph, we establish a lower bound on the $cc$-number of $C_4$-free graphs. 

The second construction arises as a particular Cartesian product. To find the $cc$-number of this graph, we derive a tight upper bound on the $cc$-number of Cartesian products of graphs. We also derive a tight upper bound on the $cc$-number of strong products of graphs. This upper bound on the $cc$-number of strong products is then used to establish that the game of Cops and Attacking Robbers is EXPTIME-complete.  

In the original game of Cops and Robbers, researchers are also particularly concerned with the relation between the cop-number of a graph and its order. 
The most important problem in this area is Meyniel's Conjecture which states that for an $n$-vertex connected graph $G$ we have $c(G)= \mathcal{O}(\sqrt{n})$.

Motivated by Meyniel's Conjecture, Baird et al.\ \cite{baird} showed that, if $G$ is connected and $c(G)\geq 3$, then $|V(G)|\geq10$, with the Petersen graph being the unique connected  graph with cop-number three on ten vertices. Turcotte and Yvon \cite{turcotte} then showed that all graphs with cop-number four have at least 19 vertices, with the Robertson graph being an example with cop-number four on 19 vertices.

Clearly, by \cref{obs:obvious},  Meyniel's Conjecture is equivalent to $cc(G) =\mathcal{O}(\sqrt{n})$.
While we do not believe the game of Cops and Attacking Robbers to be a practical pathway to resolving this long-standing conjecture,
once \cref{con:2k} is confirmed, 
it is natural to consider the minimum order of a graph with $cc=2c=2k$.
Motivated by known examples for $k \in \{2,3\}$, Clow et al.\ \cite{clow} made the following conjecture. 

\begin{conjecture} [Clow et al.\ \cite{clow}]
    \label{con:minimum}
    Let $G$ be a connected graph of order $n$ such that $cc(G)-c(G)\geq k$. If $k=2$, then $n \geq 15$; if $k=3$ then $n \geq 58$.  
\end{conjecture}

In \cref{S:2cG}, we will disprove \cref{con:minimum} by constructing two graphs of smaller order, one for each $k \in \{2,3\}$. 

We point out that the 7-cycle is an example of a graph with $cc$-number three. With the aid of a computer, one can verify that all connected graphs on six and fewer vertices have $cc$-number at most two. Consequently, the 7-cycle is a graph with $cc$-number three of minimum order. The next step would be to consider the minimum order of a graph with $cc$-number four. In disproving \cref{con:minimum} for $k=2$, we make some partial progress towards resolving this question in \cref{S:2cG}.

\paragraph{Organisation of the paper}
In \cref{S:ter}, we give pertinent terminology used throughout the paper.
Then in \cref{S:2cG} and \cref{S:Car} we construct graphs that confirm \cref{con:deltak,con:2k}.
We also investigate the $cc$-number of Cartesian and strong products of graphs by deriving tight upper bounds on the $cc$-number of graphs arising from these products.
Furthermore, in \cref{S:comple}, we give some results on the computational complexity of the game of Cops and Attacking Robbers.
Lastly, in \cref{S:elim}, we investigate the elimination number of a graph. 
This is a parameter associated with the game of Cops and Attacking Robbers that considers the minimum number of cops that the robber can guarantee will be attacked before his capture.
For each $k\in \mathds{N}$, we show that there exists a graph $G$ with arbitrarily large $cc(G)=k$ on which the robber can always eliminate $k-1$ cops before being captured.

\section{Terminology}
\label{S:ter}

We use the standard $G$ and $H$ to denote a graph; we let $V(G)$ denote the set of vertices of $G$ and $E(G)$ for its set of edges. All graphs are finite and contain no multiple edges. We will generally assume that all graphs are loop-less. When this last assumption is not made, it will be clearly stated. If $\{x,y\} \in E(G)$, we write $x \sim y$; if $\{x,y\} \not\in E(G)$, we write $x \nsim y$.
The \emph{open neighbourhood} of $v \in V(G)$ is the set $N(v)=\{w \mid w \sim v\} $, and the \emph{closed neighbourhood} of $v \in V(G)$ is the set $N[v]=\{w \mid w \sim v\} \cup \{v\}$.
A \emph{corner} of $G$ is a vertex $u$ for which there exists a vertex $w \neq u$ such that $N[u] \subseteq N[w]$; the vertex $w$ is said to be a \emph{cover of $u$}.

If $H$ is a subgraph of $G$, we write $H \subseteq G$. The subgraph induced by $S\subseteq V(G)$ is denoted $G[S]$.
We employ the standard $K_n$, $C_n$, and $P_n$ to denote the complete graph, cycle, and path, all on $n$ vertices, respectively.

By $\deg(v)$, we denote the degree of a vertex and by $\delta(G)$ and $\Delta(G)$, we denote the minimum and maximum degree of a graph, respectively.
A \emph{$k$-regular graph} is a graph in which every vertex is of degree $k$ and a cubic graph is a 3-regular graph.
The \emph{girth of $G$}, denoted $\girth(G)$, refers to the length of a smallest cycle in $G$.
A \emph{dominating set of $G$} is a set $S \subseteq V(G)$ such that every vertex in $V(G) - S$ is adjacent to at least one vertex in $S$.
The \emph{domination number of a graph $G$}, denoted $\gamma(G)$, is the cardinality of a minimum dominating set of $G$. 
The \emph{distance between two vertices} refers to the length of a shortest path between the two vertices, e.g. $\dist(u,v) = 0$ if and only if $u = v$.
The \emph{distance between edges $e$ and $e'$}, denoted $\dist(e, e')$, refers to the minimum distance between their respective endpoints, e.g. $\dist(e,e') = 0$ if and only if $e$ and $e'$ share a common endpoint.

We will also use graph products to produce an example that confirms \cref{con:deltak}.
\emph{Graph products} are binary operations on two graphs $G$ and $H$ that give rise to a third graph on vertex set $V(G) \times V(H)$ with adjacency between vertices defined as a function of the adjacency in $G$ and $H$.
The graphs $G$ and $H$ are the \emph{factors} of the product.
\begin{itemize}
    \item In the \emph{strong product of $G$ with $H$}, denoted $G \boxtimes H$, we have $(g_1, h_1) \sim (g_2, h_2)$ if and only if $g_1 \sim g_2$ in $G$ or $g_1=g_2$, and $h_1\sim h_2$ in $H$ or $h_1=h_2$.
    \item In the \emph{Cartesian product of $G$ with $H$}, denoted $G \mathrel{\square} H$, we have $(g_1, h_1)\sim (g_2, h_2)$ if and only if $g_1 \sim g_2$ in $G$ and $h_1 = h_2$, or $h_1 \sim h_2$ in $H$ and $g_1 = g_2$.
\end{itemize}

We shall use $\otimes$ to refer to any of the two products defined above. Lastly, note that both products are associative and commutative.

\section{Graphs with Cop-Number $k$ and $cc$-Number $2k$}
\label{S:2cG}

Recall from \cref{obs:obvious} that, for every graph $G$, we have $cc(G) \leq 2c(G)$. In this section, we construct for all $k \in \mathbb{N}$ connected graphs $G_k$ with $c(G_k) = k$ and $cc(G_k) = 2k$, thereby confirming both \cref{con:2k,con:deltak}. 

Once we have constructed a graph $G_k$, we will show that $c(G_k) \leq k$ and $cc(G_k) \geq 2k$, which, by \cref{obs:obvious}, implies that $c(G_k) = k$ and $cc(G_k) = 2k$.
To show that $c(G_k) \leq k$, we give a strategy for $k$ cops to win in the classical game on $G_k$. Then, to show that $cc(G_k) \geq 2k$, we use the following lemma, which states that for every graph $G$ with $C_4 \not\subseteq G$, we have $cc(G) \geq \min\{\gamma(G),\delta(G)\}$. 
This lemma is analogous to the classical lemma of Aigner and Fromme~\cite{AIGNER1984} that states $c(G) \geq \min\{\gamma(G),\delta(G)\}$, provided  $C_3, C_4 \not \subseteq G$, meaning that $\girth(G) \geq 5$.

\begin{lemma}
    \label{lem:C4}
    If $G$ is a graph such that $C_4 \not\subseteq G$, then $cc(G) \geq \min \{\gamma(G), \delta(G)\}$. 
    Moreover, if no vertex in $G$ of degree~$\delta(G)$ is contained in a triangle, then $cc(G) \geq \min \{\gamma(G), \delta(G)+1\}$.
\end{lemma}
\begin{proof}
    Suppose the game of Cops and Attacking Robbers is played on $G$ with $k$ cops, where $k < \gamma(G)$ and $k < \delta(G)$ (respectively $k \leq \delta(G)$ under the restrictive assumption). We show that in each turn, the robber is able to move to a vertex (by possibly attacking a cop) that is not in the closed neighbourhood of a cop. Since $k < \gamma(G)$, we may initially position the robber on a vertex that is not adjacent to the initial position of any cop.

    Now, suppose that it is the robber's turn and that he is currently positioned on a vertex $r$. Observe that the robber can move to a vertex $x \in N(r)$ without being captured on the cops' next turn if and only if there is no vertex $y \in N[x]$ on which there is at least one cop if $y \neq x$, or at least two cops if $y=x$. If such a vertex $y$ does exist, we say that the cops on $y$ \textit{protect} vertex $x$. If $m \geq 1$ cops sit together on some vertex $y$, they protect at most $m$ vertices of $N(r)$, since
    \textbf{(a)}~they protect at most one vertex that is not $y$ because two such vertices would form a $C_4$ together with $r$ and $y$, and
    \textbf{(b)}~they protect $y$ only if $m \geq 2$. Thus, in total, the $k$ cops together protect at most $k$ vertices of $N(r)$. If $k < \delta(G)$, then there exists an unprotected vertex in $N(r)$, to which the robber can move without being captured.

    We now prove the second statement, in which $k = \delta(G)$ and $r$ is a vertex of degree~$\delta(G)$ that is not contained in a triangle. In this case, $m \geq 2$ cops sitting together on some vertex $y$ cannot protect more than one vertex. If both $y$ and some other vertex $x$ are protected, then these two vertices and $r$ form a forbidden triangle.
    Thus, the cops can only protect all vertices of $N(r)$ if they sit on pairwise distinct vertices.
    Furthermore, note that a single cop that is adjacent to $r$ does not protect any vertex.
    If such a cop exists, the $k$ cops together protect at most $k-1$ vertices, and we are done. Otherwise, the robber can simply remain on $r$ without being captured on the cops' next turn.
\end{proof}

For every $k \in \mathbb{N}$, we seek to construct a graph $G_k$ with $c(G_k) = k$ and $cc(G_k) = 2k$.
For $k=1$, it suffices to take $G_1 = P_4$.
It is easy to see that $c(P_4) = 1$. Since $P_4$ has no universal vertex, it follows that $\gamma(P_4) \geq 2$ and in fact $cc(P_4) \geq 2$~\cite{bonato}.
We point out that \cref{lem:C4} also gives $cc(P_4) \geq 2$, since $C_4 \not\subseteq P_4$, $\delta(P_4) = 1$, and no vertex of degree $\delta(P_4)$ is contained in a triangle.

To slowly motivate and illustrate our general construction of the graph $G_k$ for all $k \in \mathbb{N}$, we address the cases $k=2$ and $k=3$ separately. We also address these two cases on their own to disprove \cref{con:minimum}. Although our general construction will apply to these two cases, the order of the resulting graphs will be much greater than 15 and 58. 

\begin{figure}[htpb]
    \centering
    \includegraphics{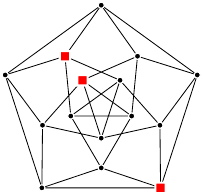}
    \caption{A dominating set of order three of the line graph of the Petersen graph, drawn in red.}
    \label{fig:dom}
\end{figure}

The case $k=2$ was initially addressed by Bonato et al.~\cite{bonato}. In this case, Bonato et al.\ constructed a graph $G$ of order 15 for which they claimed that $c(G) = 2$ and $cc(G) = 4$. The given graph was the line graph of the Petersen graph. However, in \cref{fig:dom}, we can see that this graph has domination number at most three, and thus, by \cref{obs:obvious}, $cc(G)\leq 3$. In \cref{constr:k-is-2}, we provide a correct construction for the case $k=2$. 

\begin{construction}\label{constr:k-is-2}
    We start with a $6$-cycle, denoted $H$, endowed with a proper $2$-edge colouring $\phi \colon E(H) \to \{1,2\}$. For each edge $e = uv$ of $H$, we add a vertex $m(e)$, which we call a \emph{mid-vertex}. The vertex $m(e)$ is adjacent to $u$ and $v$. Mid-vertex $m(e)$ is then assigned colour $\phi(e)$. Then, we add an edge between mid-vertices $m(e)$ and $m(e')$ if $\dist_H(e,e')=2$. Lastly, we add two vertices $s_1,s_2$ such that, for each $i \in \{1,2\}$, $s_i$ is adjacent to all mid-vertices endowed with colour~$i$.
\end{construction}

\begin{figure}[htpb]
    \centering
    \begin{subfigure}{0.39\linewidth}
        \centering
        \includegraphics[page=1]{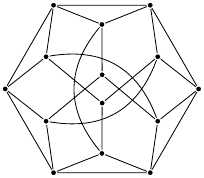}
        \caption{The graph $G_2$.}
        \label{subfig:G2-1}
    \end{subfigure}
    \begin{subfigure}{0.60\linewidth}
        \centering
        \includegraphics[page=2]{figures/14vertex-v3.pdf}
        \caption{The graph $G_2$ with a proper 2-edge colouring of $H$ and the colouring inherited by the mid-vertices. }
        \label{subfig:G2-2}
    \end{subfigure}

    \caption{Two drawings of $G_2$ with $c(G_2) = 2$ and $cc(G_2) = 4$. }
    \label{fig:14}
\end{figure}

See \cref{subfig:G2-1} for a depiction of $G_2$. 
Observe that the graph from \cref{constr:k-is-2} has 14 vertices.
Additionally, note that the subgraph induced by the mid-vertices is a perfect matching, which we denote by $M$.
The endpoints of each edge in $M$ are of distinct colours.
Refer to \cref{subfig:G2-2}.

Crucial to \cref{prop:k-is-2} is \cref{lem:C4}, which gives us a lower bound on $cc(G_2$). Although one could simply use \cref{fig:14} to verify that $G_2$ indeed satisfies the hypothesis of \cref{lem:C4}, we provide a detailed argument to gently introduce our reasoning for the main construction. 

\begin{proposition}\label{prop:k-is-2}
Let $G_2$ be the graph arising from \cref{constr:k-is-2}. Then $c(G_2) = 2$ and $cc(G_2) = 4$.
\end{proposition}
\begin{proof}
To see that $C_4 \not\subseteq G_2$, we first point out that every $4$-cycle has a vertex in $H$ because $s_1$ and $s_2$ have disjoint neighbourhoods and the subgraph of $G_2$ induced by the mid-vertices is a matching. Next, we note that a $4$-cycle cannot have exactly one vertex in $H$ since mid-vertices that correspond to adjacent edges in $H$ have distinct colour and the mid-vertices induce a perfect matching. Furthermore, a $4$-cycle cannot have exactly two vertices in $H$. If two vertices of $H$ are not consecutive in a 4-cycle,  then these two vertices have two common mid-vertex neighbours, a contradiction. Additionally, two vertices $u\sim v$ of $H$ cannot occur consecutively on a $4$-cycle, because the other two vertices would be adjacent mid-vertices $m(e)$ and $m(e')$ with $v\in e$ and $u\in e'$. This contradicts the fact that adjacent mid-vertices correspond to edges at distance two.  A $4$-cycle cannot have three vertices in $H$ because the mid-vertex of such a cycle would require its two neighbours in $H$ to be adjacent, meaning that the three vertices of the $4$-cycle in $H$ form a triangle. Lastly, note that $H$ has no $4$-cycle.

Now, observe that $\delta(G_2) = 3$ with the only vertices of degree three being $s_1$ and $s_2$. Neither $s_1$ nor $s_2$ is contained in a triangle since each matching edge in $M$ connects two mid-vertices $m(e)$ and $m(e')$ of opposite colours. Finally, using a computer, one can verify that $\gamma(G_2)=4$.
    
Consequently, by \cref{lem:C4} we have that $cc(G_2) \geq \min\{\gamma(G_2),\delta(G_2)+1\} = 4$. By \cref{obs:obvious}, it suffices to give a winning strategy for two cops $c_1$ and $c_2$ in the classical game of Cops and Robbers on $G_2$. To this end, let $C_1$ start on $s_1$ and $C_2$ start on $s_2$. In order to not get caught immediately, the robber must start on a vertex $v_r$ of $H$. Let $e_1$ and $e_2$ be the edges of $H$ incident to $v_r$ of colour $1$ and~$2$, respectively. The cops $\mathcal{C}_1$ and $\mathcal{C}_2$ move to $m(e_1)$ and $m(e_2)$, respectively, which guarantees that the robber is caught in the next move no matter whether he moves along $e_1$, moves along $e_2$, or stays at $v_r$.
\end{proof}

As a result, \cref{prop:k-is-2} disproves the first statement of \cref{con:minimum}, as $G_2$ has 14 vertices. For comparison, we remark that the smallest connected graph with cop-number four has 19 vertices~\cite{turcotte}. 

\smallskip

\begin{figure}[htb]
    \centering
    \begin{subfigure}{0.39\linewidth}
        \centering
        \includegraphics[page=1]{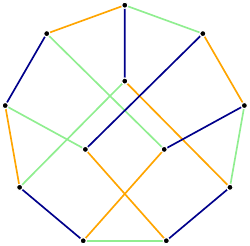}
        \caption{Proper 3-edge colouring of the triplex graph.}
        \label{subfig:tri1}
    \end{subfigure}
    \begin{subfigure}{0.60\linewidth}
        \centering
        \includegraphics[page=2]{figures/two-triplex-construction_v2.pdf}

        \caption{Illustration of the mid-vertices and some edges between mid-vertices and the two copies of the triplex graph.}
        \label{subfig:tri2}
    \end{subfigure}

    \caption{
        The triplex graph with a proper $3$-edge colouring and a graph $G_3$ on 45 vertices with $c(G_3) = 3$ and $cc(G_3) = 6$ (right).
    }
    \label{fig:two-triplex-construction}
\end{figure}

Next, we consider the case $k=3$. To do so, we provide a similar construction to \cref{constr:k-is-2}, this time to obtain a graph $G_3$ with $C_4 \not\subseteq G_3$, $\delta(G_3) = 6$, $\gamma(G_3) \geq 6$, and $c(G_3) \leq 3$.
Just as in \cref{constr:k-is-2}, our construction for $k=3$ will require a graph $H$ with $\girth(H) \geq 5$, which is endowed with a proper edge colouring $\phi$. Instead of $C_6$ as our building block, we will use the triplex graph, which is a $12$-vertex $3$-regular graph of girth~$5$ with a proper $3$-edge colouring $\phi$. See \cref{fig:two-triplex-construction} for the triplex graph with a proper 3-edge colouring.

Again, for each edge $e$ of $H$, we have a mid-vertex $m(e)$ of colour $\phi(e)$. Furthermore, we will have three vertices $s_1,s_2,s_3$ such that each $s_i$ is connected to all mid-vertices of colour~$i$.

Thus far, each mid-vertex has degree~$3$, which increases to~$4$ once we again add a matching $M$ on the mid-vertices. In order to achieve minimum degree~$6$, we now take two copies $H_1$ and $H_2$ of the triplex graph $H$. Each mid-vertex will correspond to one edge in $H_1$ and one edge in $H_2$. See Figure \ref{subfig:tri1} for an illustration.

\begin{construction}\label{constr:k-is-3}
    Let $H_1$ and $H_2$ be two copies of the triplex graph, endowed with the same proper $3$-edge colouring $\phi \colon E(H) \to [3]$, illustrated in \cref{subfig:tri1}.
    For each of $H_1$ and $H_2$, and each colour class, edges of the same colour are labelled with distinct elements of $[6]$, illustrated in \cref{subfig:tri2}.
    For each colour $i \in [3]$ and edge label $\ell \in [6]$, let $e_1 = u_1v_1$ in $H_1$ and $e_2 = u_2v_2$ in $H_2$ be the corresponding edge of colour $i$ and label $\ell$.
    Then, add a mid-vertex $m = m(e_1) = m(e_2)$ with edges to $u_1,v_1,u_2,v_2$, and assign to $m$ colour~$i$ and label~$\ell$. 
    Then, add a matching $M$ on the mid-vertices as illustrated in \cref{subfig:tri2}.
    Lastly, we add three vertices $s_1,s_2,s_3$ such that, for each $i \in \{1,2,3\}$, $s_i$ is adjacent to all mid-vertices of colour $i$. 
\end{construction}

It can be seen that the edge labels are chosen so that
\textbf{(1)}
if mid-vertices $m(e)$ and $m(e')$ are joined by an edge in $M$, then $\dist_{H_1 \cup H_2}(e,e') \geq 2$,
and
\textbf{(2)}
for any two mid-vertices $m$ and $m'$,
there is at most one copy $H_i$ of $H$ in which
the edges of $H_i$ that correspond to $m$ and $m'$ are adjacent.
This can, for example, be seen by checking all combinations of $m$ and $m'$.

Observe that $G_3$ in \cref{constr:k-is-3} has $45$ vertices. There are two copies of the $12$-vertex triplex graph $H$, $18$ mid-vertices corresponding to the $18$ edges of $H$, and three vertices $s_1,s_2,s_3$.

\begin{proposition}\label{prop:k-is-3}
Let $G_3$ be the graph arising from \cref{constr:k-is-3}. Then $c(G_3) = 3$ and $cc(G_3) = 6$.
\end{proposition}

\begin{proof}
To show that $cc(G_3) \geq 6$, we argue that $G_3$ satisfies the hypothesis of \cref{lem:C4}. It is straightforward to check that $\delta(G_3) \geq 6$. In fact, $G_3$ is $6$-regular. Moreover, $\gamma(G_3) \geq \frac17 |V(G_3)| \geq 6$ since every vertex $x \in V(G_3)$ dominates $\deg(x) + 1 = 7$ vertices.
The fact that $C_4 \not\subseteq G_3$ can be proven as in the proof of \cref{prop:k-is-2}; this time we use properties \textbf{(1)} and \textbf{(2)} of \cref{constr:k-is-3} to show that $G_3$ contains no $C_4$ with exactly two vertices in a $H_1 \cup H_2$.

To see that $c(G_3) \leq 3$, we devise a strategy for three cops $\mathcal{C}_1,\mathcal{C}_2,\mathcal{C}_3$ to capture the robber in the game of Cops and Robbers on $G_3$. To this end, let $\mathcal{C}_i$ start on $s_i$ for $i\in \{1,2,3\}$. In order to not get caught immediately, the robber must start on a vertex $v$ of $H_1 \cup H_2$. Let $e_1,e_2,e_3$ be the edges of $H_1 \cup H_2$ incident to $v$ of colour $1,2,3$, respectively. We move $\mathcal{C}_i$ to $m(e_i)$ for each $i\in \{1,2,3\}$, which guarantees that the robber is caught in the next move.
\end{proof}

\cref{prop:k-is-3} disproves the second statement of \cref{con:minimum} because $c(G_3)=3$ and $cc(G_3)=6$ but $G_3$ has 45 vertices.

\smallskip

We now consider the general case. That is, for all $k \in \mathbb{N}$, we construct a connected graph $G_k$ with $c(G_k) = k$ and $cc(G_k) = 2k$.
(We may assume that $k \geq 4$ in the following.) Again, we devise our construction with the intent to apply \cref{lem:C4}. This means that we will construct a graph $G_k$ with no $4$-cycles such that $\delta(G_k) \geq 2k$ and $c(G_k)=k$. Our approach will use combinatorial designs to construct the desired graph, which is inspired by the methods of Bonato and Burgess \cite{MR3085764} who first used designs to obtain certain Meyniel extremal graphs. To this end, we give some key design theoretic terms  and then provide an informal description of our construction.

For integers $k \geq 2$ and $k \leq q$, a \emph{transversal design}, denoted TD($k,q$), is a triple $(X, \mathcal{G}, \mathcal{B})$ satisfying the following properties. First, $X$ is a set of $kq$ elements, called \emph{points}, and $\mathcal{G}$ is a partition of $X$ into $k$ parts called \emph{groups}\footnote{These sets of points are not to be confused with algebraic groups.}, denoted $L_1, L_2, \ldots, L_k$, of size $q$ each. We interpret the groups as colours, i.e., every point $x \in X$ has a colour $i \in [k]$. The set $\mathcal{B}$ is a set of $k$-subsets of $X$, called \emph{blocks}, such that every block contains exactly one point of each colour, and every pair of points of distinct colour appears together in exactly one block. There are exactly $b=q^2$ blocks in $\mathcal{B}$, and every point in $X$ occurs in exactly $q$ blocks~\cite{handbook}. The \emph{incidence graph of a TD($k,q$)} is a bipartite graph with vertex set $X \cup \mathcal{B}$. If  $x \in X$ and $B \in \mathcal{B}$, then there exists an edge $\{x, B\}$ if and only if $x \in B$.

To construct $G_k$, we start with a TD($k,q$) that has $kq$ points and a set $\mathcal{B}$ of $b=q^2$ blocks. We let $H$ be a $k$-regular graph with $\girth(H) \geq 5$ endowed with a proper $k$-edge colouring $\phi \colon E(H) \to [k]$. In the proof of \cref{thm:main2}, we obtain such a graph $H$ from the incidence graph of a TD($q,q$).  Observe that there will be $\frac{|V(H)|}{2}$ edges per colour class.

The graph $G_k$ will contain a set of $q^2$ copies of $H$, each indexed by the elements of $\mathcal{B}$: $\{H_1,\ldots, H_{q^2}\}$. For each point $x \in L_i$, we will have a set of $\frac{|V(H)|}{2}$ mid-vertices, denoted $I_x$, each corresponding to an edge of $H$ with colour $i$. For each edge $e$ of colour $i$, we denote by $m_x(e) \in I_x$ the mid-vertex corresponding to $e$.

To ensure that mid-vertices have degree at least $2k$, each mid-vertex in $I_x$ will be adjacent to vertices of exactly $q$ copies of $H$. These $q$ copies of $H$ will be the copies of $H$ indexed by the blocks containing $x$. Unlike \cref{constr:k-is-2,constr:k-is-3}, the set of mid-vertices forms an independent set.

In order to prevent $4$-cycles in $G_k$ consisting of two mid-vertices $m,m'$ and two vertices in $H_1 \cup \cdots \cup H_{q^2}$, we ensure that any two mid-vertices have at most one common neighbour in $H_1 \cup \cdots \cup H_{q^2}$. Recall that a mid-vertex $m_x(e)$ has colour $\phi(e)$, which is also the colour of $x$. Whenever $m$ and $m'$ have different colours, there is at most one copy $H_j$ of $H$ such that $m$ and $m'$ both have neighbours in $H_j$; we will show that this property stems from the definition of a TD$(k,q)$. Whenever $m$ and $m'$ have the same colour, they have no common neighbour in $H_1 \cup \cdots \cup H_{q^2}$: if they arise from distinct points, then these points lie in the same group and hence in no common block, and if they arise from the same point, then they correspond to distinct edges of the same colour, which share no vertex since $\phi$ is proper. Hence, it will \emph{not} be necessary to find particular edge labels as in \cref{constr:k-is-3}.

We will use the properties of a TD$(k,q)$ to show that: \textbf{(1)} vertices in every copy of $H$ are adjacent to $|E(H)|$  mid-vertices, \textbf{(2)} every mid-vertex is adjacent to vertices in $q$ copies of $H$, and \textbf{(3)} any two mid-vertices of different colour share neighbours in at most one corresponding copy of $H$, while two mid-vertices of the same colour share no neighbour in $H_1 \cup \cdots \cup H_{q^2}$.

We now show that, if a TD$(k,q)$ with $k \leq q$ exists, and there exists a $k$-regular graph $H$ with $\girth(H) \geq 5$ with a proper $k$-edge colouring, then we can construct the graph $G_k$ with the desired properties.

\begin{construction}\label{constr:general-k}
Let $k\geq 4$, let $H$ be a $k$-regular graph with $\girth(H)\geq 5$ endowed with a proper $k$-edge colouring $\phi\colon E(H)\to[k]$, and for $i\in[k]$ let $E_i=\{e\in E(H)\colon \phi(e)=i\}$. Let $(X,\mathcal{G},\mathcal{B})$ be a TD$(k,q)$ with groups $L_1,\ldots,L_k$, where $k\leq q$. We construct $G_k$ as follows.
\begin{itemize}
    \item For each block $B\in\mathcal{B}$, take a copy $H_B$ of $H$.
    \item For each $i\in[k]$ and each point $x\in L_i$, let $B_1,\ldots,B_q$ be the blocks containing $x$. For each edge $e\in E_i$, let $u_jv_j$ be the copy of $e$ in $H_{B_j}$ for $j\in[q]$, and add a mid-vertex $m_x(e)$ of colour~$i$ adjacent to $u_1,v_1,\ldots,u_q,v_q$. We write $I_x=\{m_x(e)\colon e\in E_i\}$.
    \item Add $k$ vertices $s_1,\ldots,s_k$, and for each $i\in[k]$ join $s_i$ to every mid-vertex of colour~$i$.
\end{itemize}
\end{construction}

\begin{proposition}\label{prop:general-k}
    Let $G_k$ be the graph arising from \cref{constr:general-k} for given $k \geq 4$, graph $H$, and TD($k,q$) with $q \geq k$.
    Then $c(G_k) = k$ and $cc(G_k) = 2k$.
    Moreover, $G_k$ has $q(q+\frac k2)\cdot|V(H)| + k$ vertices.
\end{proposition}
\begin{proof}
    For the given TD($k,q$) we have $|\mathcal{B}| = q^2$ blocks and $|X| = kq$ points.
    Every block $B$ corresponds in $G_k$ to the copy $H_B$ of $H$, while every point $x \in L_i$ corresponds in $G_k$ to the set $I_x$ of mid-vertices, one for each edge in $E_i$.
    Since $H$ is $k$-regular and $\phi$ is a proper $k$-edge colouring, we have $|E(H)| = \frac k2 |V(H)|$ and $|E_i| = \frac12 |V(H)|$ for every $i \in [k]$.
    Hence, $H^* = \bigcup_{B\in\mathcal{B}} H_B$ has $q^2 |V(H)|$ vertices, and $|I_x| = \frac12 |V(H)|$ for each of the $kq$ points $x \in X$.
    Together with $s_1,\ldots,s_k$, this gives $|V(G_k)| = q^2|V(H)| + \frac12 kq |V(H)| + k$, as desired.

    To show that $cc(G_k) \geq 2k$, we again argue that $G_k$ satisfies the hypothesis of \cref{lem:C4}.
    First, $|V(H)| \geq k^2 + 1$ since $H$ is $k$-regular and $\girth(H) \geq 5$.
    Let $v$ be a vertex of $H_B$. For each $i\in[k]$, let $x_i$ be the point of colour $i$ in $B$ and let $e$ be the edge of colour $i$ of $H$ whose copy in $H_B$ is incident to $v$; then $m_{x_i}(e)$ is the unique mid-vertex adjacent to $v$ along this edge. Hence $v$ has exactly $k$ neighbours in $H_B$ and exactly $k$ mid-vertex neighbours, of pairwise distinct colours, and thus $\deg(v)=2k$.
    Every mid-vertex $m_x(e)$ is adjacent to the two endpoints of the copy of $e$ in each of the $q$ copies $H_B$ with $x\in B$, and to one of $s_1,\ldots,s_k$. Therefore, all mid-vertices have degree $2q+1 \geq 2k$.
    Each $s_i$ is adjacent to the $q\cdot\frac12|V(H)|$ mid-vertices of colour $i$, and $\frac12 q|V(H)| \geq \frac12(k^2+1) \geq 2k$ since $k\geq 4$.
    Thus $\delta(G_k) \geq 2k$.
    Moreover, $H^*$ has $q^2|V(H)| \geq q^2k^2$ vertices.
    Each vertex of $H^*$ dominates exactly $k+1$ vertices of $H^*$, each mid-vertex dominates exactly $2q$ vertices of $H^*$, and $s_1,\ldots,s_k$ dominate none.
    With $k+1 \leq q+1 \leq 2q$, it follows that $\gamma(G_k) \geq |V(H^*)| / (2q) \geq \frac12 qk^2 \geq \frac12 k^3 \geq 2k$.

    In order to establish that $C_4 \not\subseteq G_k$, we first show that any two distinct mid-vertices $m_x(e)$ and $m_{y}(f)$ have at most one common neighbour in $H^*$.
    If $x$ and $y$ are in distinct groups, then these two points lie in exactly one block $B$. Consequently, the corresponding two mid-vertices have possible common neighbours in $H_B$ only. Their potential neighbours can only be the endpoints of the copies of $e$ and $f$, which are distinct edges. Since these two edges share at most one vertex, $m_x(e)$ and $m_{y}(f)$ have at most one common neighbour.  
    If $x\neq y$ are in the same group, they cannot be in a block together by definition of a transversal design and thus, have no common neighbour.
    If $x=y$, then $e$ and $f$ are distinct edges of the same colour. Since $\phi$ is a proper edge colouring, they share no vertices. Again the two corresponding mid-vertices have no common neighbour.

    To see that $C_4 \not\subseteq G_k$, we observe that
    \textbf{(0)} a $4$-cycle has at least one vertex in $H^*$ because the mid-vertices form an independent set, $s_1,\ldots,s_k$ form an independent set, and $s_1,\ldots,s_k$ have pairwise disjoint neighbourhoods;
    \textbf{(1)} no $4$-cycle has exactly one vertex $v$ in $H^*$, since its two neighbours on the cycle would be mid-vertices with a common neighbour outside $H^*$, which must be some $s_i$ as the mid-vertices form an independent set, whereas the mid-vertices adjacent to $v$ have pairwise distinct colours;
    \textbf{(2)} no $4$-cycle has exactly two vertices in $H^*$: if they are consecutive on the cycle, the other two vertices would be adjacent mid-vertices, and otherwise they would be two vertices of $H^*$ with two common mid-vertex neighbours, contradicting the previous paragraph;
    \textbf{(3)} no $4$-cycle has exactly three vertices in $H^*$, since these three vertices form a path $uvw$ in some copy $H_B$, and a mid-vertex adjacent to both $u$ and $w$ forces $u\sim w$, giving a triangle in $H$; and
    \textbf{(4)} no $4$-cycle has all four vertices in $H^*$, since $H^*$ is the disjoint union of $|\mathcal{B}|$ copies of $H$ and $H$ has no $4$-cycle.

    Hence \cref{lem:C4} gives that $cc(G_k) \geq \min\{\gamma(G_k),\delta(G_k)\} \geq 2k$.
    To see that $c(G_k) \leq k$, we give a strategy for $k$ cops $C_1,\ldots,C_k$ to capture the robber in the classical game of Cops and Robbers on $G_k$.
    Let $C_i$ start on $s_i$ for $i=1,\ldots,k$.
    In order not to be caught on the cops' next turn, the robber must start on a vertex $v$ of $H^*$, say $v \in H_B$.
    For each $i\in[k]$, let $x_i$ be the point of colour $i$ in $B$, and let $e_i$ be the edge of colour $i$ of $H$ whose copy in $H_B$ is incident to $v$.
    We move $C_i$ to $m_{x_i}(e_i)$ for $i=1,\ldots,k$. These $k$ mid-vertices are adjacent to $v$ and to all $k$ neighbours of $v$ in $H_B$, so the robber is caught on the cops' next turn, no matter whether he stays on $v$ or moves to a neighbour of $v$.
    Finally, by \cref{obs:obvious}, $k\leq cc(G_k)/2 \leq c(G_k)\leq k$ and $2k\leq cc(G_k)\leq 2c(G_k)=2k$.
\end{proof}

With \cref{prop:general-k} in hand, we can now prove the main result of this section.

\begin{theorem}
    \label{thm:main2}
    For each $k \in \mathbb{N}$, there exists a connected graph $G_k$ on $\mathcal{O}(k^4)$ vertices such that $c(G_k) = k$ and $cc(G_k)=2k$.
\end{theorem}
\begin{proof}
For $k=1$, the graph $P_4$ suffices as it is a copwin graph that does not contain a universal vertex. 
The cases $k=2$ and $k=3$ are addressed by \cref{constr:k-is-2,constr:k-is-3}, respectively.

For $k \geq 4$ we apply \cref{constr:general-k}, for which we need a graph $H$ and a transversal design TD($k,q$).
A TD($k,q$) is known to exist whenever $k \leq q+1$ and $q$ is prime~\cite{handbook}.
We fix a prime $q$ with $k \leq q < 2k$, which exists by Chebyshev's Theorem~\cite{chebyshev1852} (also known as Bertrand's postulate).
This already gives the desired TD($k,q$).

We also rely on a TD$(q,q)$ to construct $H$. In a TD($q,q$), every block contains $q$ points and every point is contained in $q$ blocks. Hence, the incidence graph is a bipartite $q$-regular graph $H_0$. Since $H_0$ is bipartite and any two points appear together in at most one block, we have $\girth(H_0) \geq 5$. By K\"onig's edge coloring theorem~\cite{konig}, $H_0$ admits a proper $q$-edge colouring. Restricting $H_0$ to any $k$ colour classes (recall that $k \leq q$), we obtain a $k$-regular (bipartite) graph $H$ with $\girth(H) \geq 5$ and a proper $k$-edge colouring. Since a TD($q,q$) has $q^2$ points and $q^2$ blocks, we have $|V(H)| = 2q^2 < 8k^2$. Given the TD($k,q$) and $H$, \cref{prop:general-k} gives a graph $G_k$ with $c(G_k) = k$ and $cc(G_k) = 2k$ with
\[ |V(G_k)| = q(q+\frac k2) \cdot |V(H)| + k \leq 2k(2k + \frac k2) \cdot 8k^2 + k = \mathcal{O}(k^4),\]

which concludes the proof.
\end{proof}

\subsection{Playing with an active robber}

In the original game of Cops and Robbers, researchers have also considered a variant played with an active robber.
An \emph{active robber} is a robber that is not allowed to pass.
This particular variant has been considered in \cite{Ellison, carttree, products}. An analogue of the cop-number can then be defined as follows. 

\begin{definition}
    \label{defn:active}
    The \emph{active cop-number} of a graph $G$, denoted $c^*(G)$, is the minimum number of cops required to capture the robber in the game of Cops and Robbers played on $G$ in which the robber is not allowed to pass. 
\end{definition}

It is well-known that for connected graphs $G$,  we have $c(G)-1\leq c^*(G)\leq c(G)$ \cite{products}, with $C_4$ being an example of a graph with $c^*(C_4)=c(C_4)-1$.
We can further refine the chains of inequalities given in \cref{obs:obvious} by relating the $cc$-number of a graph $G$ and its active cop-number. Our strategy is similar to that given in the proof of \cite[Proposition 1]{Ellison} by Ellison. In \cite{Ellison}, Ellison assumed that none of the cops are allowed to pass whereas we allow the cops to pass.

\begin{theorem}
    \label{thm:active}
    For every graph $G$ we have $c(G) \leq cc(G) \leq 2c^*(G) \leq 2c(G)$.
\end{theorem}
\begin{proof}
    It suffices to show that $cc(G) \leq 2c^*(G)$. 
    To do so, we devise a strategy for $2c^*(G)$ cops for the game of Cops and Attacking Robbers, based on a winning strategy $S^*$ for $c^*(G)$ cops in the game of Cops and Robbers played with an active robber.
    
    We divide the cops into $c^*(G)$ pairs, each of which will, roughly speaking, take the place of one cop in $S^*$.
    Initially, we position both cops of each pair exactly like the corresponding cop from $S^*$.
    Within each pair, we designate one cop as the primary cop and the other as the auxiliary cop.
    
    During every turn, each auxiliary cop will move to the vertex on which the corresponding primary cop stood at the beginning of that turn.
    One implication of this is that the cops from each pair are always on the same or adjacent vertices. If the robber ever attacks a cop, the other cop from that pair can immediately capture the robber. Thus, we can assume in the following that the robber never attacks a cop.
    
    The primary cops will, roughly speaking, execute $S^*$. Specifically, the cops repeat the following sub-strategy, which lasts one or two turns (depending on how the robber acts), until the robber is captured. We shall see that before and after each repetition of the sub-strategy, the primary cops are following the strategy $S^*$.

    \
    
    First, let the robber move - or, at the start, choose an initial position.
    \begin{description}
        \item[Case 1: The robber did not pass on his previous turn.]
        The primary cop from each of the $c^*(G)$ pairs makes a move as part of the strategy $S^*$. The auxiliary cops move as dictated above. 
    
        \item[Case 2: The robber passed on his previous turn.] 
        Let $v_r$ be the vertex occupied by the robber.
        Let $w$ be any neighbour of $v_r$.
        Each primary cop makes the move that $S^*$ would advise it to make had the robber moved to $w$.
    
        In case the robber passes again on his next turn, each primary cop repeats the above strategy, this time assuming the robber has moved back to $v_r$. 
        In this case, had the cops captured the robber's pretended position on $w$, this would now result in the robber's actual capture on $G$. 

        The other case, i.e., the robber moving away from $v_r$, could be handled by the strategy $S^*$, had the primary cops not ``hastily'' moved away from their positions in the last turn.
        However, each auxiliary cop currently is exactly where the corresponding primary cop was one turn ago.
        Thus, we swap the roles of primary and auxiliary cop in each pair, and then let each new primary cop move according to $S^*$, whilst the corresponding new auxiliary cop, as always, moves to where the new primary cop just stood. The robber is then captured within a finite number of turns. 
    \end{description}
    
    Observe that after each repetition of the described sub-strategy, the current primary cops are executing $S^*$,
    and that during each repetition, $S^*$ progresses by at least one turn.
    Thus, after finitely many turns, the cops capture the robber.
\end{proof}

As a consequence of \cref{thm:active}, if  $c^*(G) \neq c(G)$, that is $c^*(G) = c(G)-1$, then $cc(G) \neq 2c(G)$. In particular $cc(G) \leq 2c(G) - 2$.

\section{Graph products}
\label{S:Car}

Our results in \cref{S:2cG} confirm \cref{con:deltak,con:2k}, i.e., there are graphs $G$ with $cc(G) = 2c(G)$.
A natural question that arises is to ask, if for all $k \in \mathbb{N}$ and $k' \in \{k, k+1, \ldots, 2k\}$ can we construct a connected graph with $c(G)=k$ and $cc(G)=k'$?
In this section, we answer this question in the affirmative for each $k \in \mathbb{N}$ and $k'=\lceil\frac{3k}{2}\rceil$.
In doing so, we also provide one additional family of graphs that confirm \cref{con:deltak}.
To obtain the desired construction, we will use one of the graph products defined in \cref{S:ter}.
We will also establish tight upper bounds on the $cc$-number of Cartesian products and strong products of graphs.
Before we proceed, we briefly give relevant terminology and background pertaining to pursuit-evasion games played on products of graphs.

\subsection{Background}
Graph products have been extensively studied in the context of pursuit-evasion games.
This is partly due to the fact that there exists several tight bounds that relate the cop-number of $G\otimes H$ to the cop-numbers of $G$ and $H$, as exemplified by \cref{thm:tos,thm:strongprod} stated below.

\begin{theorem}[Tošić \cite{tosic}]
    \label{thm:tos}
    Let $G$ and $H$ be two connected graphs.
    Then $c(G \mathrel{\square} H) \leq c(G)+c(H)$.
\end{theorem} 

The bound given in \cref{thm:tos} is tight as demonstrated by the Hamming graph.
Given $n, m \in \mathbb{N}$, the \emph{Hamming graph}, denoted $H(n,m)$, is the Cartesian product of $n$ copies of $K_m$, that is $H(n,m) = K_m \mathrel{\square} \cdots \mathrel{\square} K_m$.
Theorem 2.9 in \cite{products} gives us the exact cop-number of the Hamming graph. 

\begin{theorem}[Neufeld and Nowakowski \cite{products}]
    \label{thm:prod}
    If $m \geq 3$ and $n \geq 1$, then $c(H(n, m))=n$.
\end{theorem} 

Regarding the strong product, Nowakowski and Winkler \cite{nowakowski} prove that the class of copwin graphs is closed under this operation.
Neufeld and Nowakowski~\cite{products} establish a winning strategy for $c(G)+c(H)-1$ cops on $G \boxtimes H$ whenever $G$ or $H$ is not copwin, while Sullivan et al.~\cite{StrongProd} show that at least $c(G)+c(H)-1$ cops are needed.
These three results jointly imply \cref{thm:strongprod} below.

\begin{theorem}[Nowakowski and Winkler \cite{nowakowski}, Neufeld and Nowakowski \cite{products}, Sullivan et al. \cite{StrongProd}]
    \label{thm:strongprod}
    Let $G$ and $H$ be two connected graphs.
    Then $c(G\boxtimes H)=c(G)+c(H)-1$.
\end{theorem} 

We now give the following commonly used terminology originally introduced in \cite{products} to describe the movements of players in pursuit-evasion games played on graph products.
In particular, it will be useful to consider each player's positions onto certain induced subgraphs of $G \otimes H$.
To describe these subgraphs, we first define graph homomorphisms. Given two graphs $G$ and $H$, a \emph{graph homomorphism from $G$ to $H$} is a function $f \colon V(G) \to V(H)$ such that, if $u \sim w$ in $G$, then $f(u) \sim f(w)$ in $H$.
A \emph{retract} of $G$ is an induced subgraph $H$ of $G$ for which there exists a homomorphism from $G$ to $H$ such that $f(v_h)=v_h$ for all $v_h \in V(H)$; the homomorphism $f$ is known as a \emph{retraction}. 
As it is convenient, we assume in this section that all graphs are \emph{reflexive}, meaning that there exists a loop at every vertex.
In particular, for a graph homomorphism $f$ we may have $f(u) = f(v)$ if $u \sim v$.

For a vertex $x$ of $G$ and a vertex $y$ of $H$, we define the retracts $G_y$ and $H_x$ in the product $G \otimes H$ as the subgraphs induced by $S_y=\{(g,y)\mid g \in V(G)\}$ and $S_x=\{(x,h)\mid h \in V(H)\}$, respectively. 
In particular, in $G \mathrel{\square} H$ and $G \boxtimes H$, each $G_y$ is a copy of $G$ and each $H_x$ is a copy of $H$.
The \emph{projection of $G \otimes H$ onto $G_y$} is the graph homomorphism $\phi_{G_y} \colon V(G) \times V(H) \to V(G_y)$ such that $\phi_G(g,h)=(g, y)$; the \emph{projection of $G \otimes H$ onto $H_x$} is defined analogously.
We will also at times refer to the graph homomorphism $f \colon G \otimes H \to G$, or $f \colon G \otimes H \to H$, such that $f((g,h))=g$ when projecting onto $G$, or $f((g,h))=h$ when projecting onto $H$.
In a game of Cops and (Attacking) Robbers, a player is said to \emph{move on $G$} (respectively $H$) if their projection onto $H$ (respectively $G$) remains unchanged.
Lastly, a cop $c$ is said to \emph{shadow the robber on $G$ (respectively $H$)} if, once $c$ has captured the robber's projection onto $G$ (respectively $H$) then $c$ moves on $G\otimes H$ such that their projection onto $G$ (respectively $H$) stays the same as the robber's.

Equipped with this terminology, we give the proof of the lower bound on $c(G\boxtimes H)$ established by Sullivan et al. \cite{StrongProd}. We do so because \cite{StrongProd} is not a peer-reviewed source and we later rely on this lower bound to establish that the game of Cops and Attacking Robbers is EXPTIME-complete. 

\begin{lemma} [Sullivan et al.  \cite{StrongProd}]
Let $G$ and $H$ be two connected graphs. Then $c(G \boxtimes H)\geq c(G)+c(H)-1$.
\end{lemma}

\begin{proof}
Suppose that the game of Cops and Robbers is played on $G \boxtimes H$ with $c(G)+c(H)-2$ cops. If $c(G)=c(H)=1$, then the contradiction is obvious. Otherwise, the robber will partition the set of cops into two sets: a set $S_G$ of $c(G)-1$ cops and a set $S_H$ of $c(H)-1$ cops. On each turn, including the initial turn, the robber plays an evasive strategy for $G$ with the projection onto $G$ of the $S_G$ cops and, at the same time, an evasive strategy on $H$ with the projection onto $H$ of the $S_H$ cops. To capture the robber on $G\boxtimes H$, the projections onto $G$ and $H$ of a cop has to be the same as those of the robber. This cannot occur as the robber will ensure his projection onto $G$ is always distinct from those of $S_G$; likewise for the projection onto $H$ of $S_H$. 
\end{proof}

\subsection{Winning starting position}

When playing on $G \otimes H$, we will pay particular attention to the role that the cops' initial positions play in whether they can execute a winning strategy. Although the cops are always able to choose their starting positions, there are certain graphs, such as graph products, where a winning strategy for the cops is defined by playing the composition of two or more winning strategies. As a result, the cops are not always able to decide from which vertices to execute their second winning strategy.

In the original game, the cops' choice of initial position does not dictate whether or not they can win, provided, of course, that the graph is connected. However, in the game of Cops and Attacking Robbers, the cops' initial positions can in fact decide whether or not they can win. For example, on $C_6$ two cops can only win if they start on a dominating set of size~$2$.

This motivates the following definition. In the game of Cops and Attacking Robbers on $G$ a \emph{winning starting position for $k$ cops on $G$} is a multiset of $k$ vertices so that the cops can win if they choose these vertices as initial positions.

In particular, we are concerned about whether all cops can start on the same vertex. To this end, we introduce the following definition. 

\begin{definition}
    \label{defn:sprea}
    Let $G$ be a connected graph. The \emph{spreading $cc$-number of $G$}, denoted $\ccs(G)$, is the minimum number of cops such that, for all $v \in V(G)$, there exists a winning strategy in the game of Cops and Attacking Robbers with the additional constraint that all cops must start on $v$.
\end{definition}

\begin{lemma}
    \label{lem:spread}
    Let $G$ be a connected graph.
    Then $cc(G) \leq \ccs(G) \leq cc(G)+1$.
\end{lemma}
\begin{proof}
    Clearly, $cc(G) \leq \ccs(G)$. Now, let $cc(G)+1$ cops start on some  $v \in V(G)$.
    Then, by moving as a single cop, the $cc(G)+1$ cops safely visit each of the $cc(G)$ vertices that are part of a winning starting position, dropping off one cop at each vertex.
    Since there are always at least two cops in the group moving as one, the robber cannot attack the group without being captured. Since each cop $\mathcal{C}$ that is already dropped off is not moving, the robber cannot attack $\mathcal{C}$ without moving to an adjacent vertex first, where $\mathcal{C}$ will then capture the robber. Once we have a cop on each of the $cc(G)$ positions of a winning strategy, the $cc(G)$ cops can execute a $cc$-winning strategy.
\end{proof}

It is not too difficult to see that the spreading $cc$-number and $cc$-number differ for the cube graph $K_2 \mathrel{\square} K_2 \mathrel{\square} K_2$ and for $C_6$.

Crucial to this observation is the fact that, for both graphs, two cops must choose a dominating set of size~$2$ as their initial positions in order to capture the robber.
However, in both graphs, all dominating sets of size~$2$ are also independent sets.
Therefore, if two cops start on the same vertex, the cops cannot protect each other while moving to an independent dominating set.

A similar reasoning applies to the Petersen graph $P$.
The domination number of $P$ is~$3$ and thus, $cc(P) \leq 3$.
However, all dominating sets of size~$3$ in $P$ are independent dominating sets.
In conjunction with the fact that $\girth(P) = 5$ and $P$ is $3$-regular, it can be shown that three cops must start on a dominating set of $P$ in order to guarantee the robber's capture in the game of Cops and Attacking Robbers.
In other words, $\ccs(P) = 4$ while $cc(P) = 3$. Thus, there exist several graphs for which the cops' initial choice of starting position dictates whether they can play a $cc$-winning strategy. Our strategies for graph products are devised so as to take into consideration this aspect of the game.

\subsection{Cartesian product}

One of the main goals of this subsection is to show that there exists a graph with cop-number $k$ and $cc$-number $\frac{3}{2}k$.
To do so, we will require two upper bounds on $cc(G \mathrel{\square} H)$ in terms of $cc(G)$ and $cc(H)$.
Recall (cf.\ \cref{thm:tos}) that for the classical Cops and Robbers game we have $c(G \mathrel{\square} H) \leq c(G) + c(H)$ for every pair of connected graphs $G$ and $H$.
For the game of Cops and Attacking Robbers, a slightly weaker bound holds (cf.\ \cref{thm:CartSum}), which we will show to be tight for Hamming graphs (cf.\ \cref{thm:Hamming}).

\begin{theorem}
    \label{thm:CartSum}
    Let $G$ and $H$ be two connected graphs. Then
    \[
        cc(G \mathrel{\square} H)\leq cc(G)+cc(H)+1.
    \]
\end{theorem}
\begin{proof}
    Let $k=cc(H)$ and let $T_h=\{h_1,\ldots,h_k\}$ be a winning starting position for $k$ cops on $H$, arbitrarily ordered.
    Write $(g_r,y_r)$ for the robber's position.
    We say that a cop \emph{shadows the robber on $G_h$} if it is on $(g_r,h)$ and copies every move of the robber in $G$.
    Of particular importance to the cops' strategy are the following three facts.
 
    \begin{enumerate}[label=(F\arabic*)]
        \item
            A cop that did not move during the cops' last turn cannot be attacked. Otherwise the robber would have been adjacent to it at the start of the cops' turn, and thus, would have been captured.\label{safe-F1}
        \item
            Suppose a set of cops shadows the robber on $H$, that is, their projections onto $H$ are the same as the robber's.
            Then, the robber can only attack them along an edge of a copy of $G$, and his moves in $H$ leave the position of all players in the game on $G$ unchanged.
            Therefore, whenever the robber moves in $G$, the cops can execute a $cc$-winning strategy on $G$.
            A similar reasoning applies with the role of $G$ and $H$ exchanged.\label{safe-F2}
        \item
            If a cop shadows the robber on $G_h$ and $y_r\notin N[h]$, then the robber's projection on $H$ cannot enter $N[h]$ because the shadowing cop will then capture him. Thus, no cop on $G_h$ can be attacked.\label{safe-F3}
    \end{enumerate}
 
    Our strategy starts with $k = cc(H)$ iterations, after which we want for each $i \in \{1,\ldots,k\}$ a cop on $G_{h_i}$ that shadows the robber on $G_{h_i}$ but stays at distance at least two from the robber in $G \mathrel{\square} H$.
    At the start of iteration $i$, we may assume that we have the following configuration.
    First, we have a cop shadowing the robber on $G_{h_j}$ with $y_r\notin N[h_j]$ for each $j<i$.
    Furthermore, the other $cc(G)+cc(H)-i+2$ cops are on $G_{h_i}$ and can form a set $\mathcal{S}$ of $cc(G)$ cops positioned on a winning starting position for $G$, and a set of $\mathcal{T}$ of $t=cc(H)-i+2\geq 2$ cops on a single vertex anywhere in $G_{h_i}$. 
    For $i=1$, the cops will simply start in this configuration.
 
    \medskip

    \noindent{\bf Case 1: At the start of iteration $i$ the robber is on $G_{h_i}$.}
    The cops in $\mathcal{S}$ play a $cc$-winning strategy on $G$, answering moves of the robber in $G$ and if the robber moves in $H$, the cops in set $\mathcal{S}$ copy the robber's move on $H$.
    Each turn, the set $\mathcal{T}$ moves in $G_{h_i}$ one step towards the robber's projection onto $G$ as a single cop.
    If the robber passes in $G$ either by passing on $G\mathrel{\square} H$ or making a move in $H$, the set $\mathcal{T}$ comes one step closer.
    Thus, after finitely many turns either $\mathcal{S}$ captures the robber by \ref{safe-F2}, or $\mathcal{T}$ reaches the robber's projection onto $G_{h_i}$.
     
    In the latter case, the set $\mathcal{T}$ and the $i-1$ shadowing cops on $G_{h_1},\ldots,G_{h_{i-1}}$ now form a set $\mathcal{T}'$ of $cc(H)+1$ cops placed on the robber's copy of $H$.
    As in the proof of \cref{lem:spread}, the set $\mathcal{T} \subseteq \mathcal{T}'$ now moves as one on $H$ and drops off one cop on each of the remaining $t-1$ vertices $h_i,\ldots,h_k$.
    The cops in $\mathcal{T}'-\mathcal{T}$ remain on $h_1,\ldots,h_{i-1}$.
    In doing so, all cops in $\mathcal{T}'$ shadow the robber in $G$, i.e., always remain on the robber's projection onto $G$.
    Once $T_h$ is occupied, the robber's next move in $H$ is equivalent to choosing an initial position.
    The cops in $\mathcal{T}'$ then play a $cc$-winning strategy on $H$.
    Meanwhile the set $\mathcal{S}$ continues to play their $cc$-winning strategy on $G$. 
    By \ref{safe-F2}, the cops in each of $\mathcal{S}$ and $\mathcal{T}'$ can only be attacked in their own $cc$-game, and each move of the robber advances one of the two strategies. Hence the robber is eventually captured.
 
    \medskip
    
    \noindent{\bf Case 2: At the start of iteration $i$ the robber is not on $G_{h_i}$.}
    Now a cop on $G_{h_i}$ is adjacent to the robber only if the cop is on $(g_r,h_i)$ and $y_r\sim h_i$.

    \medskip
 
     \noindent PHASE A.
    The cops in $\mathcal{S}$ play their $cc$-winning strategy on $G$ with the robber's projection onto~$G_{h_i}$.
    If the robber moves onto $G_{h_i}$, the cops proceed as in Case 1.
    At the start of each cops' turn, if some cop $C_b$ on $G_{h_i}$ is at distance at most one from $g_r$ in $G$, Phase A ends.
    If $C_b$ is on $(g_r,h_i)$, then either $y_r\sim h_i$ and the cops capture the robber.
    However, if $y_r\notin N[h_i]$ then cop $C_b$ shadows the robber on $G_{h_i}$, which ends the iteration.
    Otherwise, cop $C_b$ is at distance one from the robber's projection in $G_{h_i}$. 
    After each move of the robber in $G$, $C_b$ moves to the robber's previous projection, which means that $C_b$ always stays adjacent to, but not on, the robber's projection in $G_{h_i}$.
    In particular, the robber can no longer move onto $G_{h_i}$ without being captured by $C_b$ in the next turn.

    When Phase A ends, we have a cop $C_b$ in $G_{h_i}$ at distance one from the robber's projection.
    No cop is attacked during Phase A, since no cop moved onto the robber's projection in $G_{h_i}$ while the robber is not on $G_{h_i}$.

    \medskip
 
     \noindent PHASE B.
    The remaining $cc(G)+cc(H)-i+1\geq c(G)$ cops play a winning strategy for the original game of Cops and Robbers on $G$, on $G_{h_i}$, with the robber's projection onto $G_{h_i}$. 
    Observe that a cop on $G_{h_i}$ cannot be attacked unless he is on the robber's projection.
    However, this cop is also adjacent to $C_b$ and thus, in this case, the robber is captured.
    Within a finite number of turns, a cop $C_s$ reaches $(g_r,h_i)$ (should the robber's projection move onto a cop's position, we argue as in Phase~A).
    If $y_r\notin N[h_i]$, then $C_s$ shadows the robber and the iteration ends.
    Otherwise, $C_s$ is adjacent to $C_b$, so attacking $C_s$ leads to capture by $C_b$; $C_s$ shadows the robber on $G_{h_i}$ and $C_b$ keeps following $C_s$.

    \medskip
 
     \noindent PHASE C. 
    We now consider the case $y_r=w\sim h_i$.
    That is, at the start of each of his turns the robber is adjacent to $C_s$.
    If he passes or moves in $H$ to a vertex of $N(h_i)$, $C_s$ captures him; if he moves onto $G_{h_i}$, he attacks $C_s$ and is captured by $C_b$.
    Consequently, he either moves in $G$ within $G_w$, or moves to $G_{w'}$ with $w'\notin N[h_i]$, which ends the iteration with $C_s$ shadowing him.
 
    Meanwhile, since $i\leq cc(H)$, we form a set $S$ of $cc(G)$ cops that does not contain $C_b$ and $C_s$.
    The only vertex of $G_{h_i}$ adjacent to the robber holds $C_s$, so $S$ moves freely on $G_{h_i}$. 
    The cops of $S$ gather on one vertex and, moving as one through $G_{h_i}$, drop off $cc(G)-1$ cops onto vertices of $G_w$ belonging to a winning starting position.
    Each dropped cop is adjacent to the rest of $S$ on the turn it enters $G_w$ and thus, by \ref{safe-F1} is safe.
 
    The last cop $C_l$ waits at $(u,h_i)$, where $(u,w)$ is its target in $G_w$.
    If the robber moves to $(u,w)$, he is adjacent to $C_l$ and is captured.
    If $g_r\nsim u$, $C_l$ moves to $(u,w)$.
    Otherwise, suppose the robber is on $(x_1,w)$ with $x_1\sim u$.
    He must move to some $(x_2,w)$.
    If $x_2\sim u$, then $C_l$ passes, $C_s$ moves to $(x_2,h_i)$ and $C_b$ moves to $(x_1,h_i)$.
    The robber must then move to some $(x_3,w)$.
    If $x_3\sim u$, then $C_s$ moves to $(x_3,h_i)$, $C_b$ moves to $(u,h_i)$ and $C_l$ moves to $(u,w)$.
    All moves are legal and $C_b$ is now adjacent to both $C_s$ and $C_l$.
    Refer to \cref{fig:CarStr} for an illustration of this configuration. 
    During this set of three moves by the cops, if a cop is attacked, then the robber is immediately captured since $C_s$, $C_b$, and $C_l$ are always adjacent to another cop.
 
    Now $S$ occupies a winning starting position on $G_w$.
    If the robber is still on $G_w$, the remaining $cc(H)-i+2$ cops on $G_{h_i}$ (including $C_s$ and $C_b$) gather on one vertex, move as one onto $G_w$, and we proceed as in Case 1 with $G_w$ instead of $G_{h_i}$.
 
    \begin{figure}[htpb]
        \centering
        \includegraphics[width=0.7\linewidth]{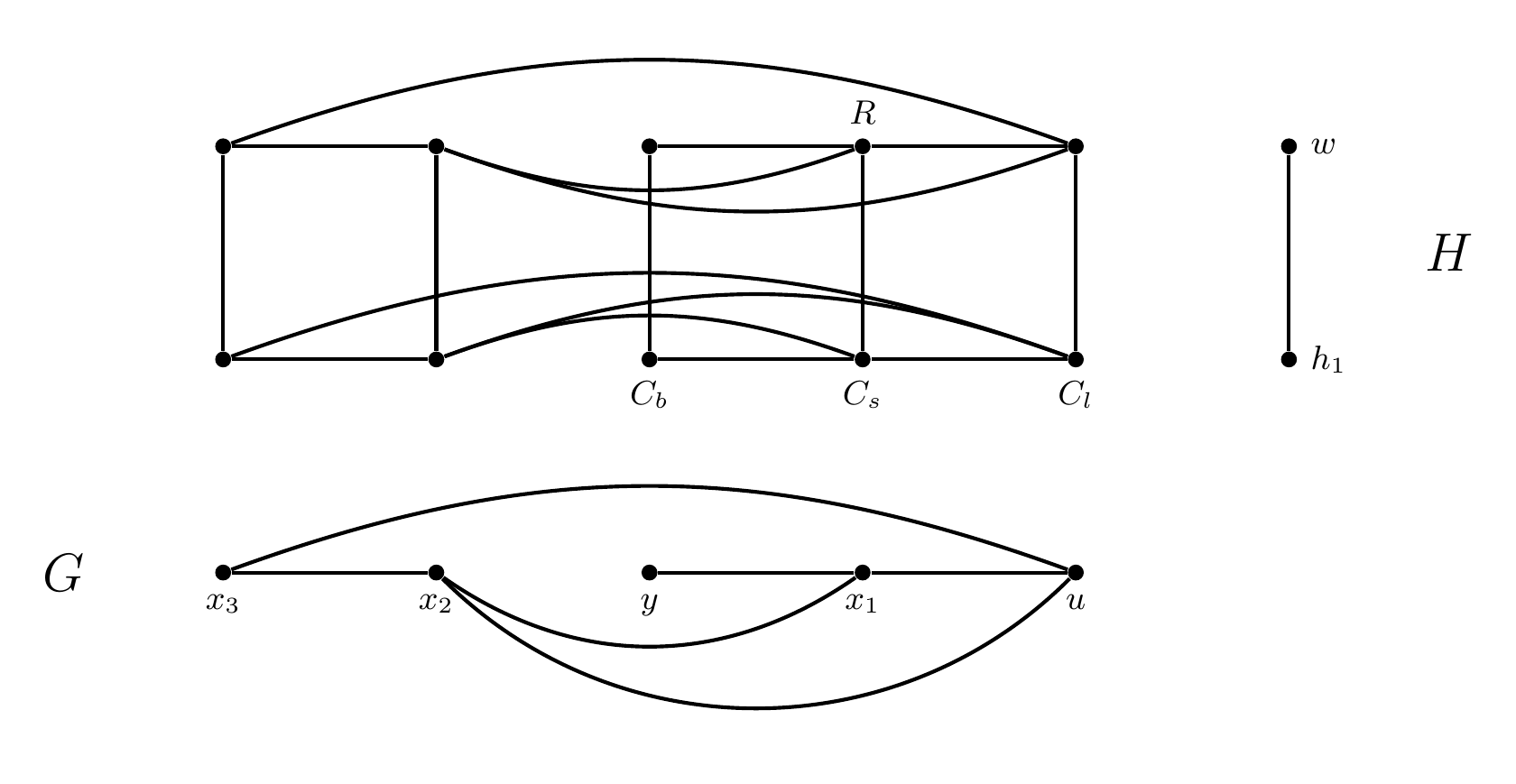}
        \caption{Positioning of the three cops $C_b$, $C_s$ and $C_l$ at the end of the cops' turn.}
        \label{fig:CarStr}
    \end{figure}
 
    \medskip

    \noindent{\bf Moving to the next iteration.}
    If iteration $i$ ends with a cop shadowing the robber on $G_{h_i}$ and $y_r\notin N[h_i]$, then by \ref{safe-F3} the robber cannot be adjacent to a vertex of $G_{h_i}$.
    The remaining $cc(G)+cc(H)-i+1$ free cops (those on $G_w$ first step back to $G_{h_i}$) gather on a single vertex of $G_{h_i}$ and move as one to $G_{h_{i+1}}$.
    Then, just as in the proof of \cref{lem:spread}, they drop off $cc(G)$ cops on a winning starting position for $G$, while the remaining $cc(H)-i+1\geq 2$ cops stay together.
    This is the configuration required at the start of iteration $i+1$.
 
    \medskip

    \noindent{\bf Final stage.}
    After iteration $k$, there are $k = cc(H)$ shadowing cops occupying $T_h$ in the robber's copy of $H$.
    These $k$ cops play a $cc$-winning strategy on $H$ while shadowing the robber on $G$.
    The remaining $cc(G)+1$ cops move as one to the robber's copy of $G$. 
    From the vertex where they arrive, they play a spreading winning strategy on $G$, answering moves in $G$ and copying moves in $H$.
    By \ref{safe-F2}, each set of cops can only be attacked in its own game, and each move of the robber advances one of the two strategies, thereby guaranteeing the robber's capture within a finite number of turns. 
\end{proof}

When $\ccs(G)=cc(G)$ and $\ccs(H)=cc(H)$, where $cc(G), cc(H) \geq 2$, \cref{thm:Cartspread} improves the upper bound of \cref{thm:CartSum}. Details of the strategy are omitted because the strategy is very similar to the strategy in Theorem \ref{thm:CartSum}.

\begin{theorem}
    \label{thm:Cartspread}
    Let $G$ and $H$ be two connected graphs such that $cc(G), cc(H) \geq 2$. Then 
    \[
        cc(G\mathrel{\square} H)\leq \ccs(G\mathrel{\square} H) \leq \ccs(G)+\ccs(H).
    \]
\end{theorem}
\begin{proof}
    It suffices to show that $\ccs(G\mathrel{\square} H) \leq \ccs(G)+\ccs(H)$.
    All cops are to be placed on a single vertex of $G_v$ where $v$ is any arbitrary vertex of $H$.
    If the robber is on $G_v$, then we apply the strategy played in Case 1 of the proof of \cref{thm:CartSum}, this time with a  $cc$-spreading strategy. 
    Otherwise, just as in Case 2 of the proof of \cref{thm:CartSum}, the cops will play a spreading $cc$-winning strategy until there is a cop  $C_b$ within distance one of the robber's projection and then a winning strategy from the original on $G_v$ to ensure that a cop $C_s$ captures the robber's projection onto $G_v$ while also being adjacent to $C_b$. 
    Since $cc(H) \geq 2$, there are still $\ccs(G)$ available cops. 
    The remaining $\ccs(G)$ cops then execute a winning strategy from the original game of Cops and Robbers.
    They can do so safely without a cop being attacked because the robber cannot move onto $G_v$ without being captured by $C_s$.
    This then results in there being two cops shadowing the robber on $G_v$.
    The cop $C_b$ is no longer needed to protect $C_s$, and thus, there are now at least $\ccs(G)$ cops available.
    The remaining cops play a winning strategy from the original game  $\ccs(H)-2$ times until there are $\ccs(H)$ cops shadowing the robber on $G_v$.
    These $\ccs(H)$ cops then execute a spreading winning strategy whenever the robber moves in $H$ while the remaining $\ccs(G)$ will move as one cop onto the copy of $G$ occupied by the robber and will execute a $cc$-spreading strategy on $G$ to force the robber to make a move in $H$.
    A similar reasoning as that of the final stage of the proof of \cref{thm:CartSum} guarantees that the cops are able to capture the robber. 
\end{proof}

Our next objective is to apply \cref{thm:CartSum,thm:Cartspread} to establish the existence of a second graph $G$ for which $cc(G)-c(G) \geq k$ for each $k \in \mathbb{N}$ with this second graph being the Hamming graph with $m\geq 4$.
The Hamming graph will also show that both bounds of \cref{thm:CartSum,thm:Cartspread} are tight.
Specifically, we will show that, when $m\geq 4$, $cc(H(n,m))=\lceil\frac{3n}{2}\rceil$.
To show that $cc(H(n,m))\geq \lceil\frac{3n}{2}\rceil$, we must first establish that $\gamma(H(n,m))\geq\lceil\frac{3n}{2}\rceil$. 

\begin{lemma}
    \label{lem:General-dom}
    Let $m\geq 4$ and $n\geq 2$. Then $\gamma(H(n,m)) \geq \lceil\frac{3n}{2}\rceil$.
\end{lemma}
\begin{proof}
    Note that $H(n,m)$ is an $n(m-1)$-regular graph.
    We will apply the bound $\gamma(G) \geq \frac{|V(G)|}{\Delta(G)+1}$:
    \[
        \gamma(H(n,m)) \geq \lceil \frac{|V(H(n,m))|}{\Delta(H(n,m))+1} \rceil = \lceil \frac{m^n}{n(m-1)+1} \rceil \geq  \lceil \frac{4^n}{3n+1} \rceil\geq\lceil\frac{3n}{2}\rceil.\qedhere
    \]
\end{proof}

\begin{theorem}
    \label{thm:Hamming}
    Let $n,m$ be positive integers such that $m \geq 4$ and $n \geq 2$. Then $cc(H(n,m))=\lceil\frac{3n}{2}\rceil$.
\end{theorem}
\begin{proof}
    First, we show that at least $\lceil\frac{3n}{2}\rceil$ cops are needed.
    Suppose the game is played with fewer than $\lceil\frac{3n}{2}\rceil$ cops.
    By \cref{lem:General-dom}, the robber can start on a vertex that is not adjacent to any cop.
    We now show that, if the robber is on $v_r$ at the start of his turn, he can move to a vertex on which he cannot be captured on the cops' next turn (possibly by attacking another cop).

    Let $v_r$ denote the robber's position at the beginning of his turn. 
    By definition of the Cartesian product, the subgraph induced by the open neighbourhood of $v_r$ consists of the disjoint union of $n$ cliques of order $m-1$.
    Let $c_0$, $c_1$, and $c_2$ denote the number of cliques occupied by zero, one, and at least two cops, respectively.
    Thus, we presently have at least $c_1+2c_2$ cops.
    However, a cop that is the only cop occupying a clique must be adjacent to another cop.
    Otherwise, the robber can avoid capture by attacking this cop. 
    Note that two cops on distinct cliques cannot be adjacent.  

    Next, we count the number of cops that must be located outside of $N(v_r)$.
    A cop that is located on $x$, where $x \not\in N[v_r]$, is adjacent to at most two vertices in $N(v_r)$.
    Therefore, we require at least $\frac{(m-1)c_0+c_1}{2}$ such cops to dominate all vertices of the $c_0$ cliques and to be adjacent to each single cop located on one of the $c_1$ cliques.
    Thus, since $m \geq 4$, we require at least $\frac{3c_0+c_1}{2}$ additional cops that are not located in $N(v_r)$.
    This means that, in total, we require at least $\frac{3c_0+c_1}{2}+c_1+2c_2 \geq \frac{3(c_0+c_1+c_2)}{2}=\frac{3n}{2}$ cops to prevent the robber from having a safe move.
    Since we are playing with fewer cops, the robber has a safe move.

    \medskip
 
    Conversely, we show that $\lceil \frac{3n}{2}\rceil$ cops suffice. 
    To do so, we consider two cases.

    \noindent {\bf Case 1:} $n$ is even.
    We will prove the stronger statement $\ccs(H(n,m))=\lceil\frac{3n}{2}\rceil$ by way of induction on $n$.

    For the base case $n=2$, we will show that $\ccs(H(2,m))\leq 3$.
    We define a $cc$-spreading winning strategy for three cops. 
    On their first turn, all three cops will start on an arbitrary vertex $(a_0, b_0)$.
    Once the robber has selected his initial starting position $(x_0, y_0)$, if he is not already adjacent to a cop, then one cop moves to $(a_0, y_0)$, another moves to $(x_0, b_0)$, and the last cop passes. 
    On his next turn, if the robber attacks one of the two cops on $(x_0, b_0)$ or $(a_0, y_0)$, he is captured by the cop sitting on $(a_0, b_0)$.
    If he moves to $(x_0, y_1)$ or $(x_1, y_0)$, he is captured by one of the cops on $(x_0, b_0)$ and $(a_0, y_0)$. 

    For the induction step, observe that $H(n,m)=H(n-2,m)\mathrel{\square} H(2,m)$.
    By the base case, $\ccs(H(2,m))=cc(H(2,m))=3$ and by the induction hypothesis, $\ccs(H(n-2,m))=\frac{3(n-2)}{2}$.
    Note that $\ccs(H(n-2,m))\geq 2$.
    By \cref{thm:Cartspread},  
    \[
        \ccs(H(n,m))\leq 3+(n+\frac{n}{2}-3)=\frac{3n}{2}.
    \]

    \noindent {\bf Case 2:} $n$ is odd.
    By Case 1, we have that $cc(H(n-1,m))=n+\frac{n-1}{2}-1$.
    Since 
    \[
        H(n,m)=H(n-1,m)\mathrel{\square} K_m.
    \]
    \cref{thm:CartSum} implies that $cc((H(n,m))\leq n-1+\frac{n-1}{2}+2=n+\lceil\frac{n}{2}\rceil$. 
\end{proof}

As a consequence of \cref{thm:Hamming}, bounds given in \cref{thm:CartSum,thm:Cartspread} are tight. 
Furthermore, \cref{thm:prod,thm:Hamming} jointly imply that $cc(H(n,m))-c(H(n,m))=\lceil\frac{n}{2}\rceil$ for each $n \geq 2$, which gives another construction confirming \cref{con:deltak}. 
Lastly, we point out that \cref{thm:Hamming} complements \cref{thm:main2} by establishing the existence of a graph with $cc$-number $\frac{3}{2}$ times its cop-number. In conjunction with a path on four vertices for $k=1$,  \cref{thm:Hamming} establishes the following result. 

\begin{theorem}
    \label{thm:main32}
    For each $k \in \mathbb{N}$, there exists a graph $G$ such that $c(G)=k$ and $cc(G)=\lceil\frac{3k}{2}\rceil$. 
\end{theorem}

\subsection{Strong product}
\label{S:Strong}

Next, we consider the game of Cops and Attacking Robbers on the strong product of graphs. 
Our main motivation is to derive an analogous bound as that of \cref{thm:strongprod}, that is, to bound $cc(G \boxtimes H)$ in terms of $cc(G)$ and $cc(H)$.
In \cite{haidar}, Haidar claimed to have shown that $cc(G\boxtimes H) \leq cc(G)+cc(H)-1$.
However, with the aid of a computer, we can show that if $G=K_2 \mathrel{\square} K_2 \mathrel{\square} K_2$ is the cube graph, then $cc(G \mathrel{\boxtimes} G)=4$. 
Since $cc(G)=2$, the bound $cc(G\boxtimes H) \leq cc(G)+cc(H)-1$ is incorrect.

In this section, we derive a correct upper bound on $cc(G\boxtimes H)$.
Namely, we will establish that $cc(G \boxtimes H) \leq c(G) + \ccs(H) - 1$, as long as $c(H)\geq 2$. 
This new upper bound is not only accurate, it actually represents a significant improvement over the term $cc(G)+cc(H)-1$ for factors $G$ with $cc(G)-c(G)\geq k$ and $k \geq 2$, such as graphs given in \cref{thm:main2,thm:main32}. 

To accurately describe the cops' strategy on $G \boxtimes H$, we will require the cops to play on a particular retract of $H$. 
Before we give the formal definition in \cref{def:core}, let us provide some motivation first.

Our strategy on $G \boxtimes H$ is inspired by a strategy devised by Neufeld and Nowakowski~\cite{products}.
One of the most important aspects of our strategy, described in the proof of \cref{thm:prodatk}, is the execution of a winning strategy from the original game of Cops and Robbers by $c(G)$ cops to capture the robber's projection onto $G$.
To be able to do so without being attacked by the robber, we will show that each of these $c(G)$ cops can do their part in a winning strategy from the original game in $G$, while also ensuring that their respective projection onto $H$ is at distance at least two from that of the robber at the end of their turn. As a result, none of the $c(G)$ cops can be attacked by the robber on $G \boxtimes H$. To this end, we will define the Avoidance Strategy on $H$ below.

First, we give several key assumptions and definitions. We will assume that $c(H)\geq 2$ and thus, that $H$ is not a copwin graph.
As a result, each cop will be able to pretend that the robber's projection onto $H$ is a cop and replicate an evasive strategy for $H$ from the original game. In order for each cop to do so, we will require that each cop remain on a particular retract of $H$ described in \cref{def:core} below. 

\begin{definition}
    \label{def:core}
    Let $H$ be a finite connected graph and $L=(X_1, \ldots, X_t)$ be a tuple of subsets of $V(H)$ such that, for each $i\in \{2,\ldots, t+1\}$, $H_i=H-\cup_{r=1}^{i-1}X_{r}$ where $H_1=H$, $X_i$ is a non-empty set of corners of $H_i$ when $1\leqslant i \leqslant t$, each of which has a cover in $H_{i+1}$, and $H_{t+1}$ has no corner. 
    We call $H_{t+1}$ a \emph{dismantling of $H$}.
\end{definition}

Our definition of the dismantling of a graph is inspired from an algorithm devised by Clarke et al.~\cite{capturetime} to compute the capture time of a copwin graph. In fact, Theorem 4.1 of \cite{capturetime} implies that a graph is copwin if and only if its dismantling is $K_1$.

In \cref{def:core}, the graph $H_{i+1}$ is a retract of $H_i$ since one can apply a homomorphism that maps each corner of $H_i$ to its cover in $H_{i+1}$ and fixes the remaining vertices.  Thus, a dismantling is a retract of $H$. 
Note that, if $H$ is not copwin, then its dismantling has no corners, and must be a connected graph on at least four vertices since $H$ is itself connected and all connected graphs on three vertices are copwin.

\smallskip

\noindent {\bf Avoidance Strategy on $H$ for a single cop:}
Let $H$ be a connected graph that is not copwin and let $H'$ be the dismantling of $H$ with $f\colon H \to H'$ being the retraction map.
Since $H$ is not copwin, $H'$ has at least four vertices, none of which are corners.
Let $v_r$ be the robber's position on $H$.
Suppose that the cop is on $v_c \in V(H')$ such that $v_c \neq f(v_r)$ and that it is the cop's turn. 
Then, the cop will move to a vertex of $H'$ that is not adjacent to $f(v_r)$. 
Since $H'$ has no corners, this move is always possible. 

Since $f$ is a graph homomorphism, a cop that executes the Avoidance Strategy is always at distance at least two away from the robber in $H$ by the end of his turn.
Therefore, it is possible for this cop to avoid the robber indefinitely. 

\smallskip

Now, suppose that there are $k\geq 2$ cops on $H$.
We will show that, for any initial state on $H$, it is always possible to reach a state in which there are $k-1$ cops that are each playing an Avoidance Strategy and a single cop following one of these $k-1$ cops by remaining at distance at most one from this cop. 

\smallskip

\noindent {\bf Avoidance Strategy on $H$ for $k$ cops:}
Place $k\geq 2$ cops on $h_0 \in V(H')$.
If $v_r$ is the robber's position and $f(v_r)\neq h_0$, then each cop can begin an Avoidance Strategy.
Otherwise, suppose that $f(v_r)=h_0$.
Then $k-1$ cops move to $h_1 \in V(H')$, with $h_0\sim h_1$, and one cop remains on $h_0$.
If, after the robber's next turn, $f(v_r) \neq h_1$, then each of the $k-1$ cops initiates an Avoidance Strategy with the cop on $h_0$ following one of the $k-1$ cops. 
Otherwise, if $f(v_r)=h_1$, then the cop on $h_0$ initiates an Avoidance Strategy.
The $k-1$ cops on $h_1$ repeat the above strategy, this time moving from $h_1$ back to $h_0$, until $k-1$ cops have initiated an Avoidance Strategy for a single cop. In the last round, the last cop that does not initiate an Avoidance Strategy follows one of the cop that does so. By the end of the Avoidance Strategy on $H$ for $k$ cops, there are $k-1$ cops playing an Avoidance Strategy for a single cop, and one cop which follows one of the $k-1$ cops. 

\smallskip

Observe that, if the Avoidance Strategy on $H$ for $k$ cops is played in the game of Cops and Attacking Robbers, the cops cannot be attacked on $H$ without immediately capturing the robber as they always have backup or are at least distance two away from the robber at the end of their turn.

We are now ready to establish the following upper bound on $cc(G \boxtimes H)$. 

\begin{theorem}
    \label{thm:prodatk}
    Let $G$ and $H$ be connected graphs such that $c(H) \geq 2$. 
    Then 
    \[
        cc(G\boxtimes H)\leq \ccs(G \boxtimes H) \leq c(G) + \ccs(H) - 1.
    \]  
\end{theorem}
\begin{proof} 
    First, consider the case in which $G$ is copwin. We play with $c(G) + \ccs(H) - 1 = \ccs(H)$ cops where $\ccs(H) \geq cc(H) \geq 2$. All cops start on an arbitrary vertex $(g_0,h_0)$ and play as one cop on $G_{h_0}$ to capture the robber's projection onto $G_{h_0}$.
    They cannot be attacked at this stage without immediately winning because all cops are on the same vertex.  Once the robber's projection onto $G_{h_0}$ is captured, the $\ccs(H)$ cops shadow the robber on $G$ and play a spreading winning strategy on $H$, thereby capturing the robber on $G \boxtimes H$.

    Now, we assume  that $c(G) \geq 2$.
    Let $G'$ and $H'$ be the dismantling of $G$ and $H$, respectively.
    Then $G'$ and $H'$ have at least four vertices.
    All cops start on an arbitrary vertex $(g_0,h_0)$ with $h_0\in V(H')$ and $g_0\in V(G')$. Note that all cops can start on any arbitrary vertex and then move to  $(g_0,h_0)$ without being attacked.

    \begin{description}
        \item[Step 1:] 
            The cops play an Avoidance Strategy on $H_{g_0}$ for $k = c(G)+\ccs(H)-1$ cops.
            The cops cannot be attacked during this step since they are either adjacent to another cop or always move to a vertex non-adjacent to the robber's. This step ends when the projection onto $H$ of $k-1$ cops is distinct from the robber's and the remaining cop is adjacent to one of the $k-1$ other cops.

        \item[Step 2:]
            The cops will aim to capture the robber's projection onto $G$.
            A set of $c(G)$ cops, chosen from the set of cops playing an Avoidance Strategy on $H$, will execute a winning strategy from the original game played on $G$ while each playing an Avoidance Strategy on $H$.
            The remaining $k - c(G)$ cops simply continue their Avoidance Strategy on $H_{g_0}$.
            Since all $k$ cops play an Avoidance Strategy on $H$, no cop is attacked.
            Within a finite number of turns, one of the $c(G)$ cops, call it $C_s$,  captures the robber's projection onto $G$.
            Then $C_s$ will now shadow the robber onto his current copy of $G$, call it $G_h$.
            He can do so without being attacked because the robber cannot move to $G_{h'}$, where $h' \simeq  h$, without being captured by $C_s$.

        \item[Step 3:]
            All cops that are not $C_s$ continue to play their Avoidance Strategy while moving back to $H_{g_0}$ to start a $k-1$-cops Avoidance Strategy on $G$.
            Once on $H_{g_0}$, they will continue their Avoidance Strategy on $H$ and play an Avoidance Strategy for $k-1$ cops on $G$. Once the projection onto $G$ of at least $k-2$ cops is distinct from the robber's  each of these $k-2$ cops plays an Avoidance Strategy on $G$ while moving to $G_{h}$ with one additional cop following one of these $k-2$ cops. Note that $k \geq 3$, and thus, a non-empty set of cops initiate an Avoidance Strategy. All $k-1$ cops will then be able to move to $G_h$ since the robber cannot move to $G_{h'}$ with $h' \simeq h$ without being captured. Again, the robber cannot attack a cop during this step without being immediately captured. 
            
        \item[Step 4:]
            Once all $k$ cops are on $G_h$, a set $c(G)$ of the cops will capture the robber's projection onto $G_h$.
            They can do so without being attacked because the robber cannot move to $G_{h'}$, where $h' \simeq  h$.
            This step is repeated $\ccs(H)-1$ times until $\ccs(H)$ cops are shadowing the robber.
            Since $\ccs(H)\geq c(H)\geq 2$, there are always at least $c(G)$ cops not shadowing the robber. 
            
        \item[Step 5:]
            At the beginning of this last stage, we have $\ccs(H)$ cops sitting on the robber's projection onto $G_h$.
            These $\ccs(H)$ cops now play a $\ccs$-winning strategy on $H$ while shadowing the robber on $G$.
            Within a finite number of turns, the robber is captured on $G \boxtimes H$.\qedhere
    \end{description}
\end{proof}

Having established an upper bound on $cc(G\boxtimes H)$, a natural step is to ask whether a tight lower bound can also be derived.
It is well-known that $\max\{c(G), c(H)\} \leq c(G\boxtimes H)$.
Thus, a natural question is to ask whether $\max \{cc(G), cc(H)\} \leq cc(G \boxtimes H)$.
\cref{prop:lowerstr} shows that this lower bound does not hold.
In fact, it can be shown that $cc(G \boxtimes H)$ can be much lower than $\max \{cc(G), cc(H) \}$

\begin{proposition}
    \label{prop:lowerstr}
    For each $k \in \mathbb{N}$, there exists connected graphs $G$ and $H$ such that 
    \[
        \max\{cc(G), cc(H)\} \geq cc(G \boxtimes H) + k.
    \]
\end{proposition}
\begin{proof}
    Given $k \in \mathbb{N}$, let $G$ and $H'$ be two graphs such that $cc(G)=2c(G)=4k$ and $cc(H')=2c(H')=2k$.
    (For example, take the graphs constructed in \cref{S:2cG}.)
    Let $H = H'\boxtimes C_4$.
    By \cref{thm:prodatk}, $cc(H)\leq c(H')+2-1=k+1$ and thus, $\max\{cc(G), cc(H)\}=4k$.
    Moreover, note that proof of \cref{thm:prodatk} also implies that $\ccs(H' \boxtimes C_4) \leq c(H')+\ccs(C_4)-1$ since the given strategy has all cops start on the same vertex.
    Therefore, by \cref{thm:prodatk}, we have that $cc(G \boxtimes H) \leq c(G)+\ccs(H)-1\leq 2k+(k+1)-1=3k$.
    It follows that $\max\{cc(G), cc(H)\} = 4k = 3k + k \geq cc(G \boxtimes H) + k$.
\end{proof}

\section{Computational complexity}
\label{S:comple}

Kinnersley~\cite{kinnersley} considered the complexity of the decision problem of determining whether a given graph is $k$-copwin.
The game of Cops and Robbers is in EXPTIME since there exist algorithms that can decide if a graph on $n$ vertices is $k$-copwin with time complexity $\mathcal{O}(n^{2k+2})$~\cite{Mac} and another algorithm that runs in $\mathcal{O}(kn^{k+2})$~\cite{petr} time complexity.

Kinnersley showed that, given a graph $G$ and $k \in \mathbb{N}$, the decision problem \quotes{Is $G$ $k$-copwin?} is EXPTIME-complete, thereby establishing the following theorem. 

\begin{theorem} [Kinnersley, \cite{kinnersley}]
    \label{thm:compl}
    The game of Cops and Robbers is EXPTIME-complete. 
\end{theorem}

Intuitively, the same decision problem for the game of Cops and Attacking Robbers should be at least as difficult as in the original game.
We confirm this intuition in \cref{thm:comple}.  

\begin{theorem}
    \label{thm:comple}
    The game of Cops and Attacking Robbers is EXPTIME-complete.
\end{theorem}
\begin{proof}
    The algorithms of \cite{petr} can be adapted to the game of Cops and Attacking Robbers. To adapt the algorithm to attacking mechanics, we extend the set of states by assigning a different label to each cop that is eliminated. This does not affect the algorithm’s asymptotic time complexity. As a result, Cops and Attacking Robbers is in EXPTIME. 

    Per \cref{thm:compl}, the classical game of Cops and Robbers is EXPTIME-complete. 
    As a result, it suffices to give a polynomial-time reduction of the decision problem \quotes{Can $k$ cops win on $G$ in Cops and Robbers?} to the analogue problem in Cops and Attacking Robbers. 
    Consider a Cops and Robbers instance $(G, k)$. 
    Suppose $G$ has $d$ connected components $G_1,\dots, G_d$. 
    Then, we let $H=G\boxtimes C_4$.
    Observe that $H$ is the vertex-disjoint union of $G_1\boxtimes C_4, \ldots, G_d\boxtimes C_4$. 
    The pair $(H, k+d)$ is a Cops and Attacking Robbers instance.

    By \cref{thm:strongprod} for the lower bound, and \cref{thm:prodatk} for the upper bound, we have
    \[
        c(G_i)+1=c(G_i)+c(C_4)-1 \leq c(G_i \boxtimes C_4) \leq cc(G_i\boxtimes C_4) \leq c(G_i)+1 \quad \\ \quad \Rightarrow cc(G_i\boxtimes C_4)=c(G_i)+1.
    \]
    As a result, we have 
    \[
        cc(H)=\sum_{i=1}^dcc(G_i\boxtimes C_4)=\sum_{i=1}^d (c(G_i)+1)=c(G)+d.
    \]
    Therefore, $(G, k)$ is a YES instance if and only if $(H, k+d)$ is a YES instance.
    Since $H$ can be constructed in polynomial time from $G$, the statement follows. 
\end{proof}

\section{Eliminating Cops}
\label{S:elim}
In this last section, we consider a new parameter related to the game of Cops and Attacking Robbers.
This new parameter considers the minimum number of cops whose elimination the robber can guarantee.

\begin{definition}

Let $G$ be a graph and let $k \geq cc(G)$.
The \emph{$k$-elimination number} of $G$, denoted $elim_k(G)$, is
the maximum number of cops such that,
in the game of Cops and Attacking Robbers played on $G$ with $k$ cops,
the robber has a strategy to indefinitely avoid capture or attack at least $elim_k(G)$ cops.
\end{definition}

The elimination number is defined relative to $G$ and the number of cops playing the game of Cops and Attacking Robbers on $G$. It is always at most $k-1$. Clearly, $\elim(G)=0$ if and only if $k\geq\gamma(G)$. Otherwise, if the robber is not captured on the cops' first turn, he can always eliminate at least one cop since at least one cop must be adjacent to the robber at the beginning of the robber's last turn. This last statement gives rise to the following observation.

\begin{observation}
\label{obs:upp}
 If $\elim(G)=c$, and $c\geq 1$, then there exists a strategy for the robber such that, if it is the beginning of the robber's last turn, the robber has eliminated at least $c-1$ cops.
\end{observation}

Naturally, one might ask if it is possible to construct a graph $G$ such that if $k=cc(G)$ then $\elim(G)=k-1$, which is the worst-case scenario for the cops if they were to seek to minimize the number of eliminated cops while playing with as few cops as possible. In \cref{thm:rooted}, we show that, for every $k \in \mathbb{N}$, there exists a graph with $cc$-number $k$ and $k$-elimination number $k-1$. To construct the desired graph, we will require the following auxiliary construction similar to \cref{constr:general-k}.

\begin{construction}
\label{cons:gammak}
Let $k \geq 2$. If $k=2$, then let $\Gamma_2=C_4$. Otherwise, if $k\geq 3$, let $H_k$ be the $k$-regular graph of girth at least five from \cref{thm:main2} (that is, the subgraph of the incidence graph of a TD($q,q$), which can be obtained for any $k \geq 3$). We construct the graph $\Gamma_k$ as follows. First we start with a graph $H_k$. For each  $e \in E(H_k)$, we add a \emph{mid-vertex} $m(e)$. Then, we add a single vertex $s$ which is referred to as the \emph{starting vertex}. Each mid-vertex $m(e)$ is adjacent to $s$ and to the two endpoints of $e$.
\end{construction}

Observe that each $\Gamma_k$ is connected. Crucial to our main construction is the $cc$-number of $\Gamma_k$ and a lower bound on its $k$-elimination number. 

\begin{proposition}
\label{prop:Gammak}
Let $k \geq 3$. Then $cc(\Gamma_k)=k$. Furthermore, $k$ cops have a winning strategy on $\Gamma_k$ such that, if the robber moves to the starting vertex of $\Gamma_k$, he is immediately captured.
\end{proposition}

\begin{proof}
First, we show that $k$ cops have a winning strategy. Place all $k$ cops on starting vertex $s$. If the robber is initially on a mid-vertex, then the cops win on their next turn. Thus, we assume that the robber is on a vertex of $H_k$, call it $v_r$. Then, the $k$ cops move to the $k$  mid-vertices corresponding to an edge incident to $v_r$. Thus, all vertices in $N[v_r]$ are adjacent to a cop. If the robber does not attack a cop, he is captured on the cop's next turn. Therefore, we may assume that the robber attacks a cop and that this cop sat on a vertex $m(\{v_r, w\})$. Since the mid-vertices form an independent set, the cops cannot immediately capture the robber. Instead, one of the remaining $k-1$ cops moves to $v_r$ while the other cops pass. If the robber attacks the cop on $v_r$ or moves to $s$, he is captured by one of the $k-2$ cops still sitting on a mid-vertex. If he passes or moves to $w$, he is captured by the cop on $v_r$.

Conversely, suppose that the game is played with $k-1$ cops. We claim that the robber can indefinitely avoid capture by remaining on $H_k$. Recall that $|V(H_k)| \geq 2k^2$, as established in the proof of \cref{thm:main2}. Every vertex in $\Gamma_k$ has at most $k$ neighbours in $H_k$ not including itself. Thus, at least $\frac{2k^2}{k+1}>k$ vertices are required to dominate all vertices of the subgraph $H_k$. This means that $\gamma(\Gamma_k) > k$. Consequently, the robber can always initially place himself on a vertex of $H_k$ that is not adjacent to a cop. 

Let $v_r$ be the robber's position on $H_k$. If a cop does not sit on $H_k$, then this cop is adjacent to at most two vertices of $H_k$ and at most one vertex in $N(v_r)$. Since $\girth(H_k)\geq 5$, each vertex in $H_k$ other than $v_r$ is adjacent to at most one vertex in $N(v_r)$. Therefore, if the game is played with $k-1$ cops, there always exists at least one vertex in $N(v_r) \cap V(H_k)$ that the robber can move to without being adjacent to a cop. As a result, the robber can indefinitely avoid capture and remain on $H_k$. 
\end{proof}

Next, we aim to show that, in response to any strategy played by $k$ cops played on $\Gamma_k$, the robber can either indefinitely avoid capture, or attack at least two cops.

\begin{proposition}
\label{prop:eGammak}
If $k \geq 3$, then $\elim(\Gamma_k)\geq 2$. 
\end{proposition}

\begin{proof}
Since $\gamma(H_k)>k$, the robber may position himself on a vertex of $H_k$ on his initial turn that is not adjacent to a cop. We now show that the robber can indefinitely avoid capture or  attack a cop without being adjacent to another cop at the end of his turn.

As established in the proof of \cref{prop:Gammak}, in order for the cops to force the robber to move off $H_k$, we require one cop for each neighbour of $v_r$ in $H_k$. For each neighbour of $v_r$ in $H_k$, a cop must occupy this neighbour, an adjacent vertex in $H_k$, or a mid-vertex adjacent to this neighbour.  Suppose that all $k$ cops are on vertices of $H_k$. Then each cop is adjacent to at most one neighbour of $v_r$. Since  $\girth(H_k)\geq 5$, a cop in $N(v_r)$ cannot be adjacent to another cop that is adjacent to or on a different neighbour of $v_r$. As a result, the robber can either pass, if no cop is on $N(v_r)$, move to a vertex of $H_k$ that is not adjacent to a cop, or attack a cop that has no backup and remain on $H_k$. Note that $H_k$ is triangle-free and thus, no mid-vertex is adjacent to two vertices of $N(v_r)$. Therefore, the robber can indefinitely avoid capture unless, for each $x \in N(v_r)$,  there is exactly one cop located on  $x$, on a mid-vertex adjacent to $x$, or on a vertex of $H_k$ adjacent to $x$, and at least one cop must be on a mid-vertex adjacent to $v_r$. 

The robber can then eliminate the cop on this mid-vertex without being adjacent to another cop at the end of his turn. This is because the set of mid-vertices is an independent set and, the cop on the mid-vertex cannot be adjacent to cops on $H_k$ since this mid-vertex is adjacent to $v_r$ and an unoccupied vertex of $N(v_r)$ (if this vertex was occupied, then at least one neighbour of $v_r$ is not adjacent to a cop). No cop is located on $s$ since each of the $k$ cops is on a mid-vertex or a vertex of $H_k$. This means that the robber is not captured on the cops' next turn. Consequently, the robber is able to attack at least one more cop before being captured since on his last turn, he can attack an adjacent cop. 
\end{proof}

Next, for each $k \geq 2$, we construct a graph with $cc$-number $k$ and elimination number $k-1$, which we denote as $G_k$. Our construction is recursive, meaning that $G_k$ is constructed using $G_{k-1}$. The construction uses the rooted product of two graphs. A \emph{rooted graph} is a connected graph $H$ in which exactly one vertex is distinguished from the other vertices; this vertex is designated as the root of the graph. The \emph{rooted product of $G$ with a rooted graph $H$}, where $H$ has root $r_h$, denoted $G[H]$, is the graph on vertex set $V(G) \times V(H)$ such that $(g_1, h_1)\sim (g_2, h_2)$ if and only if $g_1 \sim g_2$ in $G$ and $h_1=h_2=r_h$ or $g_1=g_2$ and $h_1 \sim h_2$ in $H$. In lay terms, $G[H]$ is constructed by attaching a copy of $H$ to each vertex of $G$. Each copy of $H$ is attached by identifying its root vertex with the corresponding vertex of $G$. Notation introduced in Section \ref{S:Car} will also be used here. 

Unlike other graph products introduced in \cref{S:Car}, this particular product has not been considered in the context of the game of Cops and Robbers, mainly because it is not too difficult to see that $\max\{c(G), c(H)\}\leq c(G[H])\leq \max\{c(G), c(H)\}+1$. As for the $cc$-number, we have the following lemma. 

\begin{lemma}
\label{lem:lowGk}
Let $H$ be a rooted graph and $G$ be a connected graph. Then $\max\{cc(G), cc(H)\} \leq cc(G[H])$. 
\end{lemma}

\begin{proof}
First, we consider the case  $\max\{cc(G), cc(H)\}=cc(G)$ and play with one cop less. The robber positions himself on $G_{r_h}$ and plays a winning strategy against the cops' projections onto $G_{r_h}$. Suppose that, at the beginning of his turn, the robber is required to attack a cop. If the projection of this cop onto $G_{r_h}$ is not equal to that cop's actual position on $G[H]$, then this means that on his previous turn, the robber moved to a vertex adjacent to a cop. This is because there are no edges between vertices of distinct  copies of $H$ that are not roots. Thus, if the robber is required to eliminate a cop in $G_{r_h}$, he also eliminates this cop in the rooted product $G[H]$.

By a similar reasoning as the previous case, if $\max\{cc(G), cc(H)\}=cc(H)$, then by playing the game of Cops and Attacking Robbers with one less cop on $G[H]$, the robber can indefinitely avoid capture by restraining his movements to a single copy of $H$.
\end{proof}

In the context of the elimination number, we will see that this product can be used to recursively construct a graph with $\elim(G)=k-1$. Namely, we will take the rooted product of $\Gamma_k$ with a rooted graph with $\textrm{elim}_{k-1}(G_{k-1})=k-2$ to obtain a graph with $\elim(G)=k-1$. 

\begin{construction}
\label{cons:Gk}
Let $G_2$ be a path on seven vertices rooted at a leaf, denoted $s_2$. For $k \geq 3$, we define $G_k$ as the graph $\Gamma_k [G_{k-1}]$, rooted at $r_k := (s_k, r_{k-1})$, where $s_k$ is the starting vertex of $\Gamma_k$. 
\end{construction}

Observe that each vertex of the form $(v_k, r_{k-1})$ is a cut-vertex. A crucial element of the cops' strategy is that, once the robber moves into a copy of $G_{k-1}$, he cannot move to another copy of $G_{k-1}$ unless he first moves to the root of his current copy of $G_{k-1}$.

All the terminology used to describe strategies for the cops and the robber on graph products defined in \cref{S:Car} will also apply to the rooted product. Specific to \cref{cons:Gk}, we let $(\Gamma_k)_{r_{k-1}}$ and $(G_{k-1})_v$ be the subgraphs induced by vertices of $G_k$ with second coordinate $r_{k-1}$ and vertices with first coordinate $v$, respectively. The first subgraph is isomorphic to $\Gamma_k$ while the second is isomorphic to $G_{k-1}$.

\begin{theorem}
\label{thm:rooted}
For each $k \in \mathbb{N}$, there exists a connected graph $G$ with $cc(G) = k$ and $\elim(G)=k-1$.
\end{theorem}

\begin{proof}
If $k=1$, any graph with a universal vertex confirms the statement. Thus, we assume that $k\geq 2$. 

For $k \geq 2$, we claim that $G_k$ from \cref{cons:Gk} has $cc$-number $k$ and $k$-elimination number $k-1$. To show that $cc(G_k)=k$, by \cref{prop:Gammak} and \cref{lem:lowGk}, it suffices to show that $cc(G_k) \leq k$.

\noindent {\bf Statement 1}: $cc(G_k)\leq k$ with the $k$ cops having a winning strategy satisfying the following two conditions: all $k$ cops can start on $r_k$, and if the robber moves to $r_k$, he is captured on the cop's next turn. We prove this statement by way of induction.

For the base case $k=2$, it is easy to see that $cc(P_7)=2$ and that the cops have a winning strategy by both starting at the root of $P_7$, which in this case, is a leaf of $P_7$. 

Now, we play with $k \geq 3$ cops. The $k$ cops will start on vertex $(s_{k}, r_{k-1})$, the root of $G_k$. The cops will now play the following strategy with the robber's projection onto $(\Gamma_k)_{r_{k-1}}$. 

Our first goal is to show that the cops can either capture the robber on $G_k$ or have at least $k-1$ cops move onto the robber's projection on $(\Gamma_k)_{r_{k-1}}$. 

If the robber's projection is initially on a mid-vertex of $(\Gamma_k)_{r_{k-1}}$ or on $(s_{k}, r_{k-1})$, then the cops capture the robber if he is indeed on this mid-vertex or $s_k$. Otherwise, all $k$ cops move to capture the robber's projection. 

Otherwise, if the robber's projection is not initially on a mid-vertex of $(\Gamma_k)_{r_{k-1}}$, and the robber is not on $(\Gamma_k)_{r_{k-1}}$, then all $k$ cops can move to a mid-vertex adjacent to the robber's projection. On the cops' next turn, if the robber has moved onto $(\Gamma_k)_{r_{k-1}}$, he is captured. Otherwise, the $k$ cops can capture his projection on their next turn.  

Now, if the robber is on $(\Gamma_k)_{r_{k-1}}$ but not on a mid-vertex, then the $k$ cops move to the $k$ mid-vertices adjacent to the robber's position. If the robber does not attack a cop, then the cops can either capture the robber, if he remains on $(\Gamma_k)_{r_{k-1}}$, or have $k$ cops capture the robber's projection. Thus, assume the robber attacks a cop and is now sitting on a mid-vertex of $(\Gamma_k)_{r_{k-1}}$.  There are now $k-1$ cops playing on $(\Gamma_k)_{r_{k-1}}$. One cop will then move to the vertex of the subgraph $H_k$  of $(\Gamma_k)_{r_{k-1}}$ that corresponds to the robber's previous position. If the robber attacks this cop, passes, or moves to the root of  $(\Gamma_k)_{r_{k-1}}$, he is immediately captured by the remaining cops. Thus, to avoid capture on  $G_k$, the robber must move off $(\Gamma_k)_{r_{k-1}}$. The cop adjacent to his projection prevents him from moving back to $(\Gamma_k)_{r_{k-1}}$. All $k-1$ remaining cops can then move to the robber's projection. When they step onto the robber's projection, they must do so as one cop to prevent being attacked. 

In both cases, at least $k-1$ cops are sitting on the starting vertex of $(G_{k-1})_{v}$ where $v$ is the robber's projection onto $\Gamma_k$ at the end of the cops' turn. Since $k\geq 3$, if the robber attacks the $k-1$ cops on his next turn, he is immediately captured by the surviving cops. Otherwise, by the induction hypothesis, the $k-1$ cops can now execute a winning strategy on $(G_{k-1})_{v}$ such that robber does not move to the root of $(G_{k-1})_{v}$ without being immediately captured. Therefore, the set of $k-1$ cops can capture the robber on $(G_{k-1})_{v}$. Lastly, by the strategy given above and the induction hypothesis, the robber cannot move to the root of $G_k$ without being immediately captured since he cannot move to the root of $(G_{k-1})_{v}$ once the cops begin their strategy.  \\

\noindent {\bf Statement 2}: $\elim(G_k)=k-1$. Let $k\geq 3$. Suppose that the game of Cops and Attacking Robbers is played with $k$ cops and that all $k$ cops have placed themselves on $G_k$, the robber then places himself on $(\Gamma_k)_{r_{k-1}}$ and more precisely, on the subgraph $H_k$ of $(\Gamma_k)_{r_{k-1}}$, denoted as $(H_k)_{r_{k-1}}$.

By the same reasoning as the proof of \cref{prop:eGammak}, the robber can indefinitely avoid capture and remain on $(H_k)_{r_{k-1}}$ unless he is forced to move off $(H_k)_{r_{k-1}}$ by a cop sitting on an adjacent mid-vertex of $(\Gamma_k)_{r_{k-1}}$. Thus, the robber plays an evasive strategy with the cops' projection on $(\Gamma_k)_{r_{k-1}}$ until he is able to attack a cop's projection on a mid-vertex and all other neighbours in $(H_k)_{r_{k-1}}$ are adjacent to a cop. If a cop on an adjacent mid-vertex is not on $(\Gamma_k)_{r_{k-1}}$ (that is, his position in $G_k$ is not equal to his projection), then the robber moves to the neighbour in $(H_k)_{r_{k-1}}$ adjacent to that cops' projection. The robber can safely do so as this cop is not on $(\Gamma_k)_{r_{k-1}}$ and no other cop is adjacent to this vertex since the robber had no other available moves in $(H_k)_{r_{k-1}}$. 

Therefore, to prevent the robber from indefinitely avoiding capture, a cop must be sitting on a mid-vertex of $(\Gamma_k)_{r_{k-1}}$. Lastly, in order for the cops to prevent the robber from evading capture by moving to a vertex of $(H_k)_{r_{k-1}}$, the projection of exactly one cop must be on this mid-vertex. Thus, if the robber attacks the cop on a mid-vertex of $(\Gamma_k)_{r_{k-1}}$, he cannot be immediately captured by a cop for otherwise, there would have been an available move to a vertex of $(H_k)_{r_{k-1}}$ not adjacent to a cop. 

Once the robber has attacked a cop on a mid-vertex of $G_k$, call it $m$, he moves to a vertex of $(H_{k-1})_m$. The robber can move to $(H_{k-1})_m$ in two turns. At the end of the robber's second turn, the cops will have moved twice, and thus the robber is on $(H_{k-1})_m$ and the projections of all $k-1$ cops onto $(G_{k-1})_m$ are on $(m, s_{k-1})$. This occurs because all $k-1$ cops were distance two away from the robber on $(\Gamma_k)_{r_{k-1}}$ when the robber attacked a cop on $m$ and thus, by the end of the robber's second turn, all $k-1$ cops are distance at least two from the robber. As a result, the initial state is precisely that of a game played on $G_{k-1}$ this time with the cop's projection onto $(G_{k-1})_m$. 

The robber recursively applies the strategy until he attacks a cop on $G_3$. Then, the robber moves down to a leaf of the path on seven vertices corresponding to $(G_2)_m$ and attacks a cop only if a cop moves to an adjacent vertex. This allows the robber to attack at least $k-1$ cops or indefinitely avoid capture.    

\end{proof}

In conclusion, there exists connected graphs for which it is necessary for $k$ cops to sacrifice $k-1$ of their number to guarantee the robber's capture. 

We conclude this section by showing that connected graphs of girth five and greater with $cc$-number at least three do not exhibit this extremal behaviour. First, we consider graphs with no vertices of degree one, as done in \cref{lem:leaf}, and then generalize the strategy to all connected graphs of girth five and greater.

\begin{lemma}
\label{lem:leaf}
    Let $G$ be a connected graph such that $\girth(G)\geq 5$, $\delta(G)\geq 2$, and $cc(G)\leq k$ where $k \geq 3$. Then $\elim(G) \leq k-2$. 
\end{lemma}

\begin{proof}
By way of contradiction, suppose that $\elim(G)=k-1$. \cref{obs:upp} implies that the robber can indefinitely avoid capture or, by the beginning of his last turn under optimal play, eliminate $k-2$ cops.  Thus, there are two cops remaining. Assume the robber sits on $v_r$. Since $\delta(G)\geq 2$ and $\girth(G)\geq 5$, each cop is adjacent to exactly one neighbour of $v_r$ with at least one cop in $N(v_r)$. However, the cops cannot be adjacent to each other because $\girth(G)\geq 5$. This means that the robber can attack a cop that sits in $N(v_r)$ without being adjacent to the other cop, or move to a neighbour of $v_r$ that is not adjacent to a cop, thereby guaranteeing that he can indefinitely avoid capture. 
\end{proof}

To use \cref{lem:leaf} to show that, for all connected graphs of girth at least five with $cc$-number at least three, $\elim\neq k-1$,  we will require the following definition. 

\begin{definition}
The \emph{2-core} of a graph $G$ is a retract of $G$ of maximum order  that does not contain a leaf.
\end{definition}

The 2-core is obtained by iteratively mapping each leaf of $G$, or a leaf of a retract of $G$, to its unique cover. Thus, a 2-core is itself unique.  It is not too difficult to see that the girth of a 2-core is also the girth of $G$. Furthermore, a cycle of $G$ is also a cycle of its 2-core. Lastly, if $H$ is a 2-core of $G$, it is not too difficult to see that $cc(H) \leq cc(G)$ by a similar reasoning as that given in the proof of \cref{lem:lowGk}. These observations allow us to establish the following theorem.  

\begin{theorem}
Let $G$ be a connected graph such that $\girth(G)\geq 5$, and $cc(G)=k$ where $k \geq 3$. Then $\elim(G) \leq k-2$. 
\end{theorem}

\begin{proof}
Let $H$ be the 2-core of $G$ obtained from homomorphism $f: G \to H$. Since a cycle of $G$ is also a cycle of $H$, we have $\girth(H)\geq 5$. In addition, since $cc(G)\geq cc(H)$, we can place the cops on $H$ according to a winning strategy on $H$. Let $v_r$ denote the robber's position. The cops play a winning strategy on $H$ with the robber's projection onto $H$, $f(v_r)$, until one cop is adjacent to the robber's projection at the beginning of his turn. If $v_r=f(v_r)$, then by \cref{lem:leaf}, there are at least two cops on $H$ and the cops capture the robber. Otherwise, by \cref{lem:leaf} and \cref{obs:upp}, there are at least three cops on $H$ as the robber did not attack a cop on $H$ on his last turn of his strategy on $H$. The cop adjacent to $f(v_r)$ waits for the other two cops to move to $f(v_r)$. The robber cannot enter $H$ without being immediately captured because he can only enter $H$ through $f(v_r)$. The three cops then move down the tree to a leaf of $G$, thereby capturing the robber.  
\end{proof}

\section{Open problems}

This paper resolves several main conjectures related to the game of Cops and Attacking Robbers.
In this last section, we propose three problems that we believe to be natural questions that arise from our results. 

Crucial to \cref{constr:general-k} is \cref{lem:C4} which allows graphs of girth three to have $cc$-number bounded from below by their minimum degree provided that they do not contain $C_4$ as a subgraph. However, we do not know of another way to construct graphs whose $cc$-number is twice their cop-number, especially if we require these graphs to have girth at least four. To this end, we propose the following question.

\begin{question}
For each $k \in \mathbb{N}$, does there exist a connected graph $G$ such that $\girth(G)\geq 4$, $c(G)=k$, and $cc(G)=2k$? 
\end{question}

Having disproved \cref{con:minimum}, it is natural to pose the following question related to the minimum order of graphs with  $cc(G)-c(G)\geq k$. 

\begin{question}
\label{q:2}
Let $G$ be a connected graph on $n$ vertices such that $cc(G)-c(G)\geq k$. What is the smallest $n$ for which $k=2$? $k=3$?  \end{question}

We believe \cref{q:2} to be very tractable for $k=2$. It is also very likely that a graph of order smaller than 45 will have $cc$-number six and cop-number three, thus implying that the order of \cref{constr:k-is-3} is not minimum. It would also be interesting to find the minimum order of a connected graph with $cc$-number four and obtain a result analogous to \cite{turcotte}. 

Lastly, it is now known that there exists graphs with $c(G)=k$ and $cc(G)=ck$ with $c \in \{1, \frac{k+1}{k}, \frac{3}{2}, 2\}$. By \cref{obs:obvious}, $c \in [1,2]$. The following question can then be posed. 

\begin{question}
Let $A=\{\frac{cc(G)}{c(G)} \mid G \ \textrm{is a connected graph}\}$  and let $B=[1,2]$. Let $\bar{A}$ be the closure of $A$.  Is it true that $\bar{A}=B$?
\end{question}

\cref{constr:general-k} relies on constructing a graph with $cc$-number at least $2k$, showing that this graph has cop-number $k$, and relying on \cref{obs:obvious} to establish that this graph has $cc$-number exactly $2k$. To obtain a graph with $c\in (1,2)$, one will have to also define a winning strategy for $ck$ cops in the game of Cops and Attacking Robbers.   

\section{Declaration of generative AI use}

The authors chose the research direction and developed the mathematical ideas and proofs themselves. When revising the manuscript, they used Claude Opus 5.5 to help verify content and clarify the exposition. No AI tool suggested a research direction or an alternative proof. The authors reviewed the feedback and take full responsibility for the manuscript.

\section{Acknowledgements}

The authors would like to thank Alexander Clow for valuable discussions and advice.

\printbibliography
\end{document}